\documentclass[11pt,a4paper]{article}
\usepackage[T1]{fontenc}
\usepackage[left=27mm,right=27mm,top=27mm,bottom=28mm]{geometry}
\usepackage{amsmath,amssymb,amsthm,mathptmx,microtype}
\usepackage{xcolor}
\newif\ifmarkchanges
\markchangesfalse
\definecolor{revisionblue}{RGB}{0,62,182}
\newcommand{\revcolor}{\ifmarkchanges\color{revisionblue}\else\color{black}\fi}
\newenvironment{revision}{\par\begingroup\revcolor\ignorespaces}{\par\endgroup\ignorespacesafterend}
\newcommand{\F}{\mathcal F}
\usepackage[hidelinks,bookmarksnumbered=true,
pdftitle={A James constant criterion for the Kakeya maximal conjecture in three dimensions},
pdfauthor={Pingru Duan and Qi Liu},
pdfsubject={Banach space geometry and Kakeya estimates in three dimensions},
pdfkeywords={James constant, Kakeya tubes, Kakeya maximal function, Banach space geometry}]{hyperref}
\newtheorem{theorem}{Theorem}[section]
\newtheorem{lemma}[theorem]{Lemma}
\newtheorem{proposition}[theorem]{Proposition}
\newtheorem{corollary}[theorem]{Corollary}
\newcommand{\R}{\mathbb R}
\newcommand{\T}{\mathcal T}
\newcommand{\E}{\mathbb E}
\newcommand{\eps}{\varepsilon}
\newcommand{\one}{\mathbf 1}
\newcommand{\dd}{\,d}
\numberwithin{equation}{section}
\newcommand{\A}{\mathcal A}
\newcommand{\norm}[1]{\left\|#1\right\|}
\DeclareMathOperator{\dist}{dist}

\title{\bfseries A James constant criterion for the Kakeya\\
maximal conjecture in three dimensions}
\author{Pingru Duan \quad and \quad Qi Liu\textsuperscript{*}\\[6pt]
\small School of Mathematics and Statistics, Anqing Normal University\\[-1pt]
\small Anqing, Anhui 246133, China\\[2pt]
\small\href{mailto:060125101@stu.aqnu.edu.cn}{\textrm{060125101@stu.aqnu.edu.cn}}\quad
\href{mailto:liuq67@aqnu.edu.cn}{\textrm{liuq67@aqnu.edu.cn}}\\[-1pt]
\small\textsuperscript{*}Corresponding author}
\date{}

\begin{document}
\maketitle

\begin{abstract}
We explore the three-dimensional Kakeya maximal conjecture from the viewpoint of Banach space geometry. Let $J(X)$ denote the James constant of a real Banach space $X$. For a family $\mathcal S$ of $\delta$-tubes, define $X_{\mathcal S}$ by
\[
 \|a\|_{X_{\mathcal S}}=
 \left\|\sum_{T\in\mathcal S}|a_T|\,|T|^{-2/3}\one_T\right\|_{L^{3/2}}.
\]
Under the rectangular hypothesis of Wang and Zahl, we prove that the cubic volume estimate
\[
 \left|\bigcup_{T\in\T}Y(T)\right|
 \gtrsim_\eps \delta^\eps\lambda^3\sum_{T\in\T}|T|,
 \qquad Y(T)\subseteq T,\quad |Y(T)|\ge\lambda|T|,
\]
for all $\eps>0$ and $0<\lambda\le1$ is equivalent to the following condition. For every $\eps>0$, each admissible family admits a partition of its complete tubes satisfying
\[
 \T=\bigsqcup_{k=1}^{m}\T_k,\qquad
 m\lesssim_\eps\delta^{-\eps},\qquad
 \max_{1\le k\le m} J(X_{\T_k})\le \left(\frac52\right)^{2/3}.
\]
For $N$ tubes centred at the origin with directions on a regular grid, the cubic estimate holds without scale loss, yet the least number of parts at the displayed James constant threshold is of order $\log^2(2N)$. We show that this logarithmic gap is optimal.
\end{abstract}

\noindent{\small\textit{2020 Mathematics Subject Classification.} Primary 46B20, 42B25. Secondary 46E30.}

% A compact, legible display-math rhythm throughout the body.
\setlength{\abovedisplayskip}{8pt plus 2pt minus 3pt}
\setlength{\belowdisplayskip}{8pt plus 2pt minus 3pt}
\setlength{\abovedisplayshortskip}{2pt plus 2pt}
\setlength{\belowdisplayshortskip}{5pt plus 2pt minus 2pt}
\section{Introduction}\label{sec:start}

Into how many classes must a family of tubes be partitioned to control overlap after an arbitrary portion of each tube is retained? We study this question by measuring the James constant of the coefficient space generated by the retained sets. The partition must work for every subsequent choice of subsets above a given density.

Fix $0<\delta<1/100$, $L=\log(2/\delta)$ and $q=3/2$. Let $\T=(T_i)_{i=1}^N$ be a nonempty finite family of closed $\delta$-neighbourhoods of unit segments in $\R^3$. Each tube lies in the closed unit ball $\mathbb B$. All tubes have the same volume
\[
 v=|T_i|=\pi\delta^2(1+4\delta/3).
\]
We allow repeated directions and repeated tubes unless stated otherwise. The rectangular hypothesis with constant $H>0$ is
\begin{equation}\label{eq:rect}
 \#\{i:T_i\subseteq Q\}\le H ab\delta^{-2}
 \qquad\text{for every $a\times b\times 2$ rectangular prism $Q$ in any orientation.}
\end{equation}
Let $B=B(\T)$ be the least constant such that, for every $f\in L^3(\R^3)$,
\begin{equation}\label{eq:cubic}
 v\sum_i\left(\frac1v\int_{T_i}|f|\right)^3
 \le B\int_{\R^3}|f|^3 .
\end{equation}
For measurable subsets $Y_i\subseteq T_i$, called shadings, put $\theta_i=|Y_i|/v$. Testing \eqref{eq:cubic} on the indicator of their union gives
\begin{equation}\label{eq:vol}
 \left|\bigcup_iY_i\right|\ge \frac{v}{B}\sum_i\theta_i^3 .
\end{equation}

Fix $2^{2/3}<j<2$ and $0<\lambda\le1$. Write $\chi_j(\T,\lambda)$ for the least number of classes in a partition for which every choice of $Y_i$ with $|Y_i|\ge\lambda v$ gives a James constant at most $j$ in each class. A single partition must work for all such choices.

Theorem~\ref{th:list} shows that $\chi_j(\T,1)$ is comparable to the cubic averaging constant $B$. The proof also allows each tube to have its own list of available colours. Corollary~\ref{cor:criterion} gives the equivalence in the abstract at $j_*=(5/2)^{2/3}$ and identifies the sharp logarithmic loss in passing from estimates on indicators to estimates on all functions. For unit segments centred at the origin with $\asymp\delta^{-2}$ separated slopes as in Theorem~\ref{th:bush}, we obtain
\begin{equation}\label{eq:opening}
 \chi_j(\T,\lambda)\asymp \lambda^{-2}\log^2(1+\lambda/\delta).
\end{equation}
Here $\asymp$ denotes two-sided bounds up to constants, which in \eqref{eq:opening} depend on $j$ and the lower bound on $N\delta^2$. In particular, the number of classes has order $\log^2(2/\delta)$ for complete tubes and order $\delta^{-2}$ when $\lambda\le\delta$.

\begin{revision}
Theorem~\ref{th:poly} proves the upper bound in \eqref{eq:opening} for axes $x=P(u)+tu$ with $P$ polynomial and $\delta$-separated slopes in a fixed square. We use weights from $\det(DP(u)+tI)$ without invoking a Kakeya maximal estimate. For a full $\delta$-net and fixed $P$, the complete-tube partition number has order $\log^2(2/\delta)$ if this determinant has a double root on some segment parametrized by the square. Otherwise it stays bounded.
\end{revision}

How much volume does a bound on the James constant of one class guarantee? At $j_*=(5/2)^{2/3}$, Theorem~\ref{th:exact} gives
\[
 J(X_{\T})\le j_*
 \quad\Longrightarrow\quad
 \left|\bigcup_{T\in\T} T\right|\ge c_*\sum_{T\in\T}|T|,
 \qquad c_*=0.3258129084\ldots .
\]
The constant is optimal for general measurable sets. At exponent $3/2$ we determine the best lower bound for every admissible threshold and retained fraction. Under the bound $J\le j_*$, a family with volume fraction close to $c_*$ has almost all of its incidences at points of multiplicity three or four.

\begin{revision}
How much of the James condition is needed? For the sharp bound at a common retained fraction, normalized indicators of complementary index sets suffice. For varying fractions the full condition bounds $v\sum_i\theta_i^3/|\bigcup_iY_i|$ uniformly over equal-measure sets. Indicator tests on every subfamily give a sharp bound of order $\log(2N)$ (Theorem~\ref{th:hereditary}). For three complete tubes, Proposition~\ref{prop:three} separates the two partition numbers, one and two.
\end{revision}

For complete tubes, Theorem~\ref{th:example} exhibits two families with the same James constant and the same directions whose averaging constants differ by an unbounded factor. Theorem~\ref{th:separation} considers the converse question. At a common value $B=b$ and with the direction list fixed, the James constant of one family guarantees a volume fraction of order $b^{-1/2}$, while the other family has volume fraction of order $b^{-1}$. The factor $\sqrt b$ is optimal in this comparison.

For distinct tubes and $H=100$, \eqref{eq:rect} is the hypothesis of Wang and Zahl \cite[Theorem~1.2]{WZ}. Their volume bound contains the factor $\lambda^{K(\eps)}$. Corollary~\ref{cor:criterion} characterizes the corresponding bound with exponent $3$ in terms of the James partition number.

\begin{revision}
Two results distinguish the role of the norm from that of the shape of a tube. Theorem~\ref{th:list} gives sharp coefficients in the partition bounds for arbitrary nonnegative functions in $L^q$, $1<q\le2$. For $q=n/(n-1)$ this yields a characterization of the directional $L^n$ maximal estimate in every dimension $n\ge2$ (Theorem~\ref{K}). In that characterization the centres are arbitrary and the directions are separated.

For complete round tubes in $\mathbb B$, the measurable-set bound at $j_*$ admits a strict improvement. Theorem~\ref{gap} gives absolute constants $\sigma,\gamma>0$ such that
\[
 J(X_{\T})\le j_*+\sigma
 \quad\Longrightarrow\quad
 \left|\bigcup_i T_i\right|\ge(c_*+\gamma)Nv.
\]
The proof uses complementary partitions of the indices to control pair intersections near equality. After rescaling, the resulting cylinders would have to be parallel, and their normal sections would contradict a density bound for coverings by disks. Corollary~\ref{higher} gives a corresponding gain at a different threshold for $n\ge3$. These gains concern the volume fraction within one class. The number of classes in the rectangular problem remains a separate question.
\end{revision}

Section~\ref{sec:constants} introduces the coefficient spaces and averaging constants. Section~\ref{sec:lemmas} contains the technical lemmas. The proofs in Section~\ref{sec:main} use no external Kakeya estimate. {\revcolor Section~\ref{sec:gap} proves the strict volume estimates for complete tubes.} Section~\ref{sec:other} compares the James constant and the cubic averaging constant for complete tubes.

\section{James constants and tube averages}\label{sec:constants}

Let $S_X$ denote the unit sphere of a real Banach space $X$. The James constant of $X$ is
\begin{equation}\label{eq:James}
 J(X)=\sup_{x,y\in S_X}\min\{\|x+y\|,\|x-y\|\}.
\end{equation}
Thus $J(X)<2$ precisely when $X$ is uniformly nonsquare. In this case there is an $\eta>0$ such that, for every pair of unit vectors, at least one of $\|x+y\|$ and $\|x-y\|$ is at most $2-\eta$. For $\dim X\ge2$ one has $\sqrt{2}\le J(X)\le2$ \cite{GL,MNPZ}.

On a real line \eqref{eq:James} gives zero, so a singleton always satisfies the partition condition.

For a nonempty index set $I$ and shadings $Y_i$ of positive measure, let $X(Y_I)$ be $\R^I$ with the norm
\begin{equation}\label{eq:coefficient}
 \|z\|_{X(Y_I)}
 =\left\|\sum_{i\in I}|z_i|\,|Y_i|^{-1/q}\one_{Y_i}\right\|_{L^q},
 \qquad q=3/2.
\end{equation}
\begin{revision}
For complete tubes, weighted sums of this form occur in the dual formulation of the Kakeya maximal problem \cite[Proposition~22.4]{Mattila}. The coefficient space is also isometric to $L^1(m)$ for the positive atomic vector measure
\[
 m(A)=\sum_{i\in A}|Y_i|^{-1/q}\one_{Y_i}\in L^q,\qquad A\subseteq I.
\]
Indeed $\|z\|_{L^1(m)}=\|\int |z|\dd m\|_{L^q}$ by \cite[Lemma~1.2]{delCampo}. We study how the James constant of this space controls partitions of tube families and the volume of their shadings.
\end{revision}

Each coordinate vector has norm one. If the sets are pairwise disjoint up to null sets, this is the usual $\ell_q$ norm. In that case $J(X(Y_I))=2^{1/q}=2^{2/3}$ for $|I|\ge2$. Indeed, for real $a,b$ and $1<p\le2$,
\begin{equation}\label{eq:scalar}
 \frac{|a+b|^p+|a-b|^p}{2}
 \le (a^2+b^2)^{p/2}\le |a|^p+|b|^p .
\end{equation}
The first inequality follows from concavity of $t^{p/2}$. Summing over coordinates with $p=q$ gives the upper bound, and two coordinate vectors give equality.

For two sets of equal measure the intersection determines the James constant exactly. Let $\rho=|Y_1\cap Y_2|/|Y_1|$ and replace $q$ in \eqref{eq:coefficient} by any $1<p\le2$. Splitting the integral over the intersection and the two differences gives the norm
\[
 \|z\|_{p,\rho}^p=(1-\rho)\|z\|_{\ell_p}^p+\rho\|z\|_{\ell_1}^p
 \qquad (z\in\R^2).
\]
Write $J_{p,\rho}$ for its James constant and $C_{p,\rho}=1+(2^{p-1}-1)\rho$. Since
$\|z\|_{\ell_p}^p\le\|z\|_{p,\rho}^p\le C_{p,\rho}\|z\|_{\ell_p}^p$, inequality \eqref{eq:scalar} gives
\begin{equation}\label{eq:pairbound}
 \frac{\|x+y\|_{p,\rho}^p+\|x-y\|_{p,\rho}^p}{2}
 \le C_{p,\rho}\big(\|x\|_{p,\rho}^p+\|y\|_{p,\rho}^p\big).
\end{equation}
At $x=e_1$ and $y=e_2$ both signed sums have the same norm and equality holds. Hence
\begin{equation}\label{eq:pair}
 J_{p,\rho}^{\,p}=2\big[1+(2^{p-1}-1)\rho\big].
\end{equation}
For $p=2$ this gives $\rho=J_{2,\rho}^2/2-1$. For $p=3/2$ the James constant increases from $2^{2/3}$ for disjoint sets to $2$ for coincident sets. This explains the range of $j$ in the partition problem.

More precisely, for $2^{2/3}<j<2$ and $0<\lambda\le1$ let $\chi_j(\T,\lambda)$ be the smallest number of classes in a partition $\mathcal P$ of $\{1,\ldots,N\}$ satisfying
\begin{equation}\label{eq:chi}
 \sup_{\substack{Y_i\subseteq T_i,\ |Y_i|\ge\lambda v\\ i\in I}}
 J(X(Y_I))\le j\qquad \text{for every }I\in\mathcal P .
\end{equation}
The supremum runs over all measurable shadings of the tubes in the class $I$.

The averaging constant $B$ in \eqref{eq:cubic} has a dual description. For $q=3/2$ put
\begin{equation}\label{eq:dualsetup}
 D(a)=\sum_i|a_i|^q,\qquad
 P(a)^q=\frac1v\int\left(\sum_i a_i\one_{T_i}\right)^q,\qquad
 \A=\max_{\substack{a\ge0\\D(a)=1}}P(a)^q ,
\end{equation}
where $P$ is defined on nonnegative vectors. The map $Tf=(v^{-2/3}\int_{T_i}f)_i$ from $L^3(\R^3)$ to $\ell_3^N$ has norm $B^{1/3}$ by \eqref{eq:cubic}. Its adjoint satisfies $T^*a=v^{-2/3}\sum_i a_i\one_{T_i}$, so $\|T^*a\|_q=P(a)$ for $a\ge0$. By positivity we may restrict to such $a$ when computing $\|T^*\|$. Thus
\begin{equation}\label{eq:duality}
 B^{1/3}=\|T\|=\|T^*\|=\A^{1/q},
 \qquad B=\A^2 .
\end{equation}
Testing on the union of a subfamily gives the complete-tube ratio
\begin{equation}\label{eq:R}
 R=\max_{\varnothing\ne I\subseteq\{1,\ldots,N\}}
 \frac{v|I|}{|\bigcup_{i\in I}T_i|}\le B .
\end{equation}

For example, consider two complete tubes with overlap fraction $\rho$. Then $P(a)=\|a\|_{q,\rho}$ for $a\ge0$. The maximum of $P(a)^q/D(a)$ occurs at $a_1=a_2>0$ by the sharp inequality $(a_1+a_2)^q\le2^{q-1}(a_1^q+a_2^q)$. Consequently
\[
 R=\frac{2}{2-\rho},\qquad
 \A=C_{q,\rho}=\frac{J_{q,\rho}^{\,q}}2,\qquad
 B=\frac{J_{q,\rho}^{\,3}}4.
\]

For larger families the two constants need not determine each other, as Theorems~\ref{th:example} and~\ref{th:separation} show.

We use the same coefficient spaces for finite nonempty families $\F=(F_i)_{i=1}^n$ of measurable sets of positive finite measure. We use $q=3/2$ unless another exponent is specified. Let $X_q(\F)$ denote $\R^n$ with the norm
\begin{equation}\label{eq:generalnorm}
 N_q(x)=\|G_x\|_{L^q},\qquad G_x=\sum_i|x_i|\one_{F_i},\qquad
 S_{\F}=\sum_i|F_i|,\qquad U_{\F}=\left|\bigcup_i F_i\right|.
\end{equation}
The diagonal map $x_i\mapsto |F_i|^{1/q}x_i$ is an isometry onto the normalized space in \eqref{eq:coefficient}. Write $J(\F)=J(X_q(\F))$, or simply $J$ when the family is understood. For $2^{1/q}\le j<2$, set
\begin{equation}\label{eq:tau}
 \tau_j=\left(\frac{2}{1+(j-1)^3}\right)^{1/2}-1,
 \qquad c_j=\frac{\tau_j}{\sqrt2-1}.
\end{equation}
The sum $S_{\F}$ counts each point with its multiplicity. The union measure $U_{\F}$ counts each point once. We write $u(\F)=U_{\F}/S_{\F}$.

For $2^{1/q}\le j<2$ and $0<\lambda\le1$, let
\begin{equation}\label{eq:infimum}
 \Phi(j,\lambda)=\inf
 \left\{\frac{|\bigcup_i E_i|}{S_{\F}}:
 J(X_q(\F))\le j,\quad E_i\subseteq F_i,\quad
 \sum_i |E_i|\ge\lambda S_{\F}\right\}.
\end{equation}

The infimum ranges over all such families on arbitrary measure spaces and all measurable $E_i$. The James bound applies to the original sets, before any portions are removed. We also write
\begin{equation}\label{eq:generalA}
 A(\F)=\sup_{a\ne0}\frac{N_q(a)^q}{\sum_i|F_i||a_i|^q},\qquad B(\F)=A(\F)^2 .
\end{equation}

For complete tubes these constants agree with $\A$ and $B$ in \eqref{eq:duality}.

\begin{revision}
We also consider coefficient spaces generated by functions. In this setting we allow any $1<q\le2$, write $p=q/(q-1)$ and set $r=q-1=1/(p-1)$. Let $f=(f_i)_{i=1}^N$ be a family of nonnegative functions on a measure space $(\Omega,\mu)$ with $\|f_i\|_q=1$. For real coefficients put

\begin{equation}\label{norm}
 N_f(x)=\norm{\sum_i |x_i|f_i}_q,\quad
 A=\max_{x\ne0}\frac{N_f(x)^q}{\sum_i|x_i|^q},\qquad B=A^{1/r}.
\end{equation}
Write $X_f=(\R^N,N_f)$.\footnote{With the coordinatewise order, $X_f$ is a Banach lattice that is $q$-concave with constant one. The argument of Lemma~\ref{cut} extends to finite-dimensional coordinate Banach lattices with this property. For lattice concavity and uniform nonsquareness, see \cite{LT,Prus}.} The least constant in
\[
 \sum_i\left|\int_\Omega h f_i\dd\mu\right|^p
 \le B\|h\|_p^p
\]
is exactly $B$ in \eqref{norm}. Indeed, duality in $\ell_p^N$ and equality in H\"older's inequality identify the operator norm with $A^{1/q}$. Positivity allows us to take all coefficients nonnegative. For $f_i=|F_i|^{-1/q}\one_{F_i}$ at $q=3/2$ we recover \eqref{eq:generalA}.

For $2^{1/q}\le j\le2$ put
\begin{equation}\label{parameters}
 c=2^r,\qquad b=c-1,\qquad C=j^q/2=1+\eta,\qquad
 \kappa=\eta/b.
\end{equation}
In the partition estimates $2^{1/q}<j<2$, so $0<\kappa<1$. Fix $0<\lambda\le1$. A class $I$ is admissible if for \emph{every} choice $0\le g_i\le f_i$ with $\|g_i\|_q^q\ge\lambda$ the normalized family $(g_i/\|g_i\|_q)_{i\in I}$ has James constant at most $j$. Write $\chi_j^+(f,\lambda)$ for the minimum number of admissible classes. The partition is chosen before the functions $g_i$.

For normalized indicators of complete tubes, taking $g_i=v^{-1/q}\one_{Y_i}$ shows that $\chi_j(\T,\lambda)\le\chi_j^+(f,\lambda)$. Equality holds at $\lambda=1$, since then $g_i=f_i$ almost everywhere. We write $X_{\T}$ for the space of the complete tubes and use $q=3/2$ in the three-dimensional problem.
\end{revision}

\section{Technical lemmas}\label{sec:lemmas}

We first relate the James constant of a single class to the size of positive sums and to cancellation in signed sums. We then study multiplicities using random partitions of the index set. Lemma~\ref{lem:localweights} constructs a partition from local weights.

\begin{lemma}[A second moment bound]\label{lem:moment}
In the notation of \eqref{eq:generalnorm}--\eqref{eq:tau}, suppose $J\le j$. For all $h_i\ge0$ and $G=\sum_i h_i\one_{F_i}$,
\begin{equation}\label{variance}
  c_j\int G^q
 \le\int_{\{G>0\}} G^{q-2}\sum_i h_i^2\one_{F_i}
 \le\sum_i |F_i|h_i^q .
\end{equation}
In particular $U_{\F}\ge c_j S_{\F}$.
\end{lemma}
\begin{proof}
Set $\tau=\tau_j$ and $p=3$. Interpret integrands with negative powers as zero where the corresponding profile vanishes.

For nonzero vectors $u,w$ with disjoint coordinate supports and $N_q(u)\ge N_q(w)$, the sum and difference of the normalized vectors have equal norm, at most $j$. Splitting off the excess length and applying H\"older's inequality gives
\[
 \begin{aligned}
 N_q(u+w)&\le N_q(u)+(j-1)N_q(w)\\
 &\le \big(1+(j-1)^p\big)^{1/p}
       \big(N_q(u)^q+N_q(w)^q\big)^{1/q}.
 \end{aligned}
\]
The final bound is symmetric and also holds if one vector vanishes.

Split $h=u+w$ by independent fair signs $\varepsilon_i$. Set
\[
 G=\sum_i h_i\one_{F_i},\qquad
 Z=\sum_i\varepsilon_i h_i\one_{F_i},\qquad z=Z/G\quad\text{on }\{G>0\}.
\]
The resulting profiles are $(G\pm Z)/2$. Raising the preceding bound to the power $q$ and taking expectations yields
\begin{equation}\label{moment}
 \tau\int G^q\le\int G^q\,\E[f(z)-1],
 \qquad f(t)=\tfrac12\big((1+t)^q+(1-t)^q\big).
\end{equation}
All even coefficients of the binomial series for $f$ are nonnegative; the coefficient of $t^2$ is $3/8$ and $f(1)=\sqrt2$. Consequently, for $|t|\le1$, with the endpoints included by continuity,
\begin{equation}\label{series}
 \tfrac38 t^2\le f(t)-1\le(\sqrt2-1)t^2 .
\end{equation}

Since $\E Z^2=\sum_i h_i^2\one_{F_i}$, the upper estimate in \eqref{series} and \eqref{moment} give the first inequality in \eqref{variance}. The second follows from $G\ge h_i$ on $F_i$ and $q\le2$.

Finally, take $h_i=1$ and put $m=\sum_i\one_{F_i}$. Jensen's inequality on the union gives
\[
  c_j S_{\F}^q U_{\F}^{1-q}\le c_j\int m^q
  \le\int m^{q-1}\le S_{\F}^{q-1}U_{\F}^{2-q}.
\]
Division proves the volume estimate.
\end{proof}

\begin{revision}
For the next lemma we allow $1<q\le2$. The norm $N_f$ in \eqref{norm} may have generators $f_i\ge0$ of arbitrary nonzero $L^q$ norm, by diagonal scaling. In particular the lemma applies to $N_q$ in \eqref{eq:generalnorm}.

\begin{lemma}[Disjoint coordinate supports]\label{cut}
For the norm $N=N_f$ one has
\begin{equation}\label{cuts}
 \begin{aligned}
 \frac{J(X_f)^q}{2}&\le Q:=
 \sup_{(x,y)\ne(0,0)}
 \frac{N(x+y)^q+N(x-y)^q}{2(N(x)^q+N(y)^q)}\\
 &=\sup_{\substack{u,v\ge0,\ u_i v_i=0\\(u,v)\ne(0,0)}}
 \frac{N(u+v)^q}{N(u)^q+N(v)^q}.
 \end{aligned}
\end{equation}
Moreover, for $s,t\ge0$,
\begin{equation}\label{cross}
 (s+t)^q-s^q-t^q\le 2b(st)^{q/2}.
\end{equation}
\end{lemma}
\begin{proof}
The bound for $J$ follows by averaging on two unit vectors. A disjoint pair gives the lower bound for $Q$ in the asserted equality.

For the reverse inequality set $w_i=(|x_i|^q+|y_i|^q)^{1/q}$. By \eqref{eq:scalar} and the triangle inequality in $\ell_q^2$,
\[
 \frac{N(x+y)^q+N(x-y)^q}{2}\le N(w)^q.
\]
Consider the function on the box $0\le t_i\le w_i^q$ given by
\[
 N((t_i^{1/q})_i)^q+N(((w_i^q-t_i)^{1/q})_i)^q.
\]
It is concave: for $d_i\ge0$, the function $(\sum_i d_i t_i^{1/q})^q$ is homogeneous of degree one and superadditive by the triangle inequality in $\ell_q^2$; integrate with $d_i=f_i$. Some vertex of the box therefore has value at most that at $t_i=|x_i|^q$. Its coordinate choices give nonnegative disjoint vectors $u,v$ with $u+v=w$ and
\[
 N(u)^q+N(v)^q\le N(x)^q+N(y)^q.
\]
This proves the equality in \eqref{cuts}.

For \eqref{cross}, the case $st=0$ is immediate. After scaling and exchanging $s,t$ if necessary, take $s=e^x,t=e^{-x}$, $x\ge0$. By concavity of $\log\sinh(ux)$ in $1\le u\le2$ for $x>0$,
\[
 \sinh(qx)\ge(2\cosh x)^{q-1}\sinh x.
\]
Hence $(2\cosh x)^q-2\cosh(qx)$ has nonpositive derivative. Its value at zero is $2b$, proving the claim.
\end{proof}
\end{revision}

At $q=3/2$ the following estimate relates the James constant to cancellation among the indicators. For a real vector $a\ne0$, use $G_a$ from \eqref{eq:generalnorm} and write
\begin{equation}\label{eq:gamma}
 Z_a=\sum_i a_i\one_{F_i},\qquad
 \Gamma(\F)=\inf_{a\ne0}\frac{\int_{\{G_a>0\}}G_a^{q-2}Z_a^2}{\int G_a^q}.
\end{equation}
Write $\Gamma=\Gamma(\F)$ and $A=A(\F)$.
\begin{lemma}[Cancellation of signed sums]\label{lem:cancellation}
If the family contains at least two sets,
$2-J\asymp\Gamma$ and $\Gamma\le\min\{u(\F),1/A\}$.
If every set has a part of measure at least $p|F_i|$ belonging to no other set, then $\Gamma\ge p/A$.
\end{lemma}
\begin{proof}
Use $f$ from \eqref{moment}. Splitting $a$ into its positive and negative parts in \eqref{cuts} gives
\[
 \frac{2^{q-1}}{Q}-1
 =\inf_{a\ne0}\frac{\int G_a^q(f(Z_a/G_a)-1)}{\int G_a^q}.
\]
By \eqref{series}, this quantity is comparable to $\Gamma$.

For disjoint nonnegative vectors $a,b$ with $N_q(a)\ge N_q(b)>0$, splitting off the excess length of $a$ gives
\[
 N_q(a+b)\le N_q(a)+(J-1)N_q(b).
\]
Since $J\ge2^{1/q}$ by testing two coordinates, H\"older's inequality and \eqref{cuts} yield
\[
 \left(\frac{2}{1+(J-1)^3}\right)^{1/2}-1
 \ \le\ \frac{2^{q-1}}{Q}-1\ \le\ (2/J)^q-1 .
\]
Both outer quantities are comparable to $2-J$. This gives $\Gamma\asymp2-J$.

To estimate $\Gamma$ from above, fix the magnitudes $|a_i|$ and average over independent signs. The averaged numerator is bounded by
\[
 \int G_a^{q-2}\sum_i |a_i|^2\one_{F_i}
 \le \sum_i |F_i||a_i|^q.
\]
Taking magnitudes maximizing $A$ gives $\Gamma\le1/A$. Choosing all magnitudes equal to one gives an averaged ratio
\[
 \frac{\int m^{1/2}}{\int m^{3/2}}\le u(\F)
\]
by Jensen's inequality on the union.

For the lower bound, the numerator integrand equals $|a_i|^q$ on the part of $F_i$ covered exactly once. Summing on these parts gives a numerator at least $p\sum_i |F_i||a_i|^q$, whence $\Gamma\ge p/A$.
\end{proof}

In particular $J=2$ if and only if the indicators are linearly dependent modulo null sets. Indeed, $Z_a=0$ almost everywhere is equivalent to vanishing of the numerator in \eqref{eq:gamma}. The infimum is attained by compactness on $N_q(a)=1$; continuity where $G_a=0$ follows from $|Z_a|\le G_a$ and dominated convergence.

\begin{revision}
We now work with $1<q\le2$ and the parameters of \eqref{parameters}. Normalizing the two parts of a random partition separately introduces an imbalance. To estimate it, define for $-1\le t\le1$
\[
 F(t)=\frac{(1+t)^q+(1-t)^q}{2},\qquad
 H(t)=\frac{(1+t)^q-(1-t)^q}{2}-ct .
\]
The series for $(1+t)^q$ has nonnegative even coefficients and nonpositive odd coefficients of degree at least three. Since $F(1)=c$ and $H(1)=0$, we obtain
\begin{equation}\label{sigbounds}
 F(t)\le1+b t^2,\qquad
 |H(t)-(q-c)t|\le(q-c)|t|^3,\qquad tH(t)\ge0 .
\end{equation}
The endpoints follow by continuity. Here $q-c\ge0$ by convexity of $2^r$ on $[0,1]$.

\begin{lemma}[A weighted sum of signs]\label{scalar}
Let $w_i\ge0$, $\sum_i w_i=1$ and $d=\sum_i w_i\xi_i$ for independent uniform signs. If $U$ is a coordinatewise nondecreasing function of the signs with $|U|\le1$, then
\[
 \E[F(d)-U H(d)]\le1+b\sum_i w_i^q.
\]
\end{lemma}
\begin{proof}
At $q=2$ the claim is immediate. Assume $1<q<2$ and let $m=\max_i w_i$.

\emph{Case 1: $m\le1/2$.}
Conditioning on all but one sign gives $\E[U\xi_i]\ge0$. In particular $\E[Ud]\ge0$. Then \eqref{sigbounds}, $|d|\le1$ and $|U|\le1$ imply
\[
 \begin{aligned}
 \E[F(d)-UH(d)]-1
 &\le (b+q-c)\E d^2
  =r\sum_iw_i^2\\
 &\le r2^{r-1}\sum_i w_i^q
 \le b\sum_i w_i^q.
 \end{aligned}
\]
For the last inequality use $(2-r)2^{r-1}\ge1$, which follows by log concavity and equality at both endpoints.

\emph{Case 2: $m\ge1/2$.}
Label the maximum $w_1$. By $dH(d)\ge0$ in \eqref{sigbounds},
\[
 F(d)-1-UH(d)\le L(|d|),\qquad
 L(x)=(1+x)^q-1-cx .
\]
The law of $|d|$ is that of $m+\sum_{i>1}w_i\xi_i$. Since $L''(x)\le qr$ on $[0,1]$, Taylor's inequality gives
\[
 \E L(|d|)\le L(m)+(qr/2)\sum_{i>1}w_i^2
 \le L(m)+b\sum_{i>1}w_i^q.
\]
Here $w_i\le1/2$ for $i>1$ and $qr/2\le r$, so the coefficient estimate from Case~1 applies.

It remains to prove $P(x)=b x^q-L(x)\ge0$ on $[1/2,1]$. Note that
\[
 P(0)=P(1)=0,\qquad P'(0)=c-q<0,
\]
and
\[
 2^qP(1/2)=4^r-3\cdot3^r+3\cdot2^r-1>0.
\]
The last expression is the third forward difference of $x^r$ at $1$, positive by its third derivative. Thus $P$ has a root in $(0,1/2)$. Since
\[
 P''(x)=qr\big(bx^{r-1}-(1+x)^{r-1}\big)
\]
has at most one zero on $(0,1)$, Rolle's theorem rules out another distinct root in $(0,1)$. Hence $P\ge0$ on $[1/2,1]$ as required.
\end{proof}

\begin{lemma}[Normalization of complementary sums]\label{split}
For the family in \eqref{norm}, suppose $J(X_f)\le j$. Fix $a_i\ge0$, not all zero, let $G=\sum_i a_i f_i$ and split the indices by independent fair signs into two groups with sums $s,t$, respectively. Set
\[
 d=(s-t)/G,\qquad A_+=\int s^q,\qquad A_-=\int t^q,\qquad
 z=\frac{A_+-A_-}{A_++A_-}.
\]
We set $d=0$ off $\{G>0\}$. For each split,
\begin{equation}\label{tangent}
 c\int G^q\le\int G^q\big(C F(d)-z H(d)\big).
\end{equation}
\end{lemma}
\begin{proof}
Set $M=(A_++A_-)/2$ and $g(x,y)=(x+y)^q-x^q-y^q$. First assume both sums are nonzero. The normalized coefficient vectors have disjoint supports, so their sum and difference have equal norm. The James bound, multiplied after taking $q$th powers by $M$, gives
\[
 \int V(z)\le(j^q-2)M,\qquad
 V(w)=g\big(s(1+w)^{-1/q},t(1-w)^{-1/q}\big).
\]

We show that $V$ is pointwise convex on $(-1,1)$. When $st>0$, integrate the mixed derivative of $g$ to obtain
\[
 V(w)=q(q-1)st\int_0^1\!\!\int_0^1
 \frac{\dd u\dd v}{(1-w^2)^{(q-1)/q}
 (us(1-w)^{1/q}+vt(1+w)^{1/q})^{2-q}} .
\]
The two bases in the denominator are positive concave functions of $w$ for almost all $u,v$. The integrand is therefore log-convex. If $st=0$, $V$ vanishes.

We can now use the tangent inequality $V(z)\ge V(0)+zV'(0)$. Direct calculation gives
\[
 V(0)=G^q(1-F(d)/c),\qquad V'(0)=G^q H(d)/c,
 \qquad 2cM=\int G^q F(d).
\]
Substitution into the James bound above proves \eqref{tangent}. If one sum vanishes, \eqref{tangent} holds directly with slack $(C-1)c\int G^q$.
\end{proof}
\end{revision}

Keeping $1<q\le2$, for each integer $k\ge0$ let $K_k$ have the binomial distribution with parameters $k,1/2$. For $2^{1/q}\le j\le2$ put
\begin{equation}\label{eq:binomial}
 D_j(k)=k^q-j^q\E K_k^q,\quad k=0,1,\ldots,\qquad \eta_j=j^q/2-1 .
\end{equation}
Use linear interpolation between successive integers to define $D_j$ on $[0,\infty)$.

\begin{revision}
\begin{lemma}[A normalized random split]\label{lem:binomial}
If $\F$ consists of $N$ sets of positive finite measure and $J(X_q(\F))\le j$, then
\begin{equation}\label{neg}
 \int D_j(m)\le -2^{1-N}\eta_j\int m^q,\qquad m=\sum_i\one_{F_i}.
\end{equation}
\end{lemma}
\begin{proof}
Apply Lemma~\ref{split} with $f_i=|F_i|^{-1/q}\one_{F_i}$ and $a_i=|F_i|^{1/q}$, so that $G=m$.

At a fixed point, let $s$ count the incident indices assigned to the first group. To see that $\E[z\mid s=l]$ is nondecreasing in $l$, order the incident indices uniformly and put the first $l$ in that group, keeping all outside choices fixed. This raises $A_+$ and lowers $A_-$ as $l$ increases. The conditional mean is also antisymmetric about $m/2$ by exchange of groups. Thus \eqref{sigbounds} gives $\E[zH(d)]\ge0$.

Since $s$ is distributed as $K_m$ and $t=m-s$, we have
\[
 \E[m^q F(d)]=2^q\E K_m^q .
\]
The two empty-group outcomes have total probability $2^{1-N}$. Averaging \eqref{tangent}, retaining its stated slack for these outcomes, and dividing by $c$ proves \eqref{neg}.
\end{proof}

In particular $\int D_j(m)\le0$. Only normalized indicators of complementary sets of indices enter this argument. In the next two lemmas we return to $q=3/2$.
\end{revision}

\begin{lemma}[Convexity of the binomial sequence]\label{lem:convexseq}
For $q=3/2$ and $2^{1/q}\le j\le2$, every second difference
$D_j(k+2)-2D_j(k+1)+D_j(k)$ is strictly positive.
\end{lemma}
\begin{proof}
It suffices to treat $j=2$. Indeed, adding two fair trials shows that the second difference of $\E K_k^q$ is one quarter of the expectation of the second difference of $x^q$ at $x=K_k$, which is nonnegative. Denote the second differences of $D_2$ by $I_k$.

\emph{Integral representation.}
Use the identity
\[
 x^q=C_q\int_0^\infty(e^{-tx}-1+tx)t^{-q-1}\dd t,
\]
where $C_q>0$ is fixed by taking $x=1$. The integral converges at both ends; scaling proves the formula. Set
\[
 y(t)=-\log((1+e^{-t})/2),\qquad T=y^{-1},\qquad L_0=\log 2.
\]
Since $\E e^{-tK_k}=e^{-ky(t)}$, changing variables only in the binomial term yields
\begin{equation}\label{eq:kernel}
 \begin{aligned}
 I_k/C_q&=\int_0^\infty e^{-ky}(1-e^{-y})^2 W(y)\dd y,\\
 W(y)&=y^{-q-1}-\one_{(0,L_0)}(y)\,
                 \frac{2^q T'(y)}{T(y)^{q+1}} ,
 \end{aligned}
\end{equation}
where the second term is zero for $y\ge L_0$.

\emph{The sign of $W$.}
We claim that $W$ has signs $+,-,+$ on the intervals cut out by some $y_0\in(0,L_0)$ and $L_0$. To verify this, write
\[
 z=\log((1+e^t)/2),\qquad
 \sigma=z'=\frac{e^t}{1+e^t},\qquad
 F(t)=y(t)-\frac t2 e^{-z/(q+1)} .
\]
Since $y'=e^{-z}/2$, the sign of $W(y(t))$ is opposite to that of $F(t)$. Differentiating gives
\[
 \begin{aligned}
 2(q+1)e^{z/(q+1)}F'&=A(t)
   =t\sigma-(q+1)(1-e^{-qz/(q+1)}),\\
 A'&=\sigma B_1(t),
 \qquad B_1(t)=1+t(1-\sigma)-q e^{-qz/(q+1)} .
 \end{aligned}
\]
Initially $B_1(0)=1-q<0$. While $q e^{-qz/(q+1)}\ge1$,
\[
 B_1'\ge (1-\sigma)-t\sigma(1-\sigma)+\frac{q\sigma}{q+1}>0
\]
because $t(1-\sigma)\le1/e<q/(q+1)$. Afterwards $B_1>0$. It follows that $A$ first decreases and then increases. As $A(0)=0$ and $A(t)\to\infty$, it changes sign exactly once for $t>0$. The same holds for $F$, since $F(0)=0$ and $F(t)\to L_0>0$. This proves the claim.

\emph{Positivity of the second differences.}
Put $r=e^{-y_0}\in(1/2,1)$. Multiplying the integrand in \eqref{eq:kernel} by $(e^{-y}-r)(e^{-y}-1/2)$ gives a nonnegative function, whence
\[
 I_{k+2}-\tfrac12 I_{k+1}\ \ge\ r\big(I_{k+1}-\tfrac12 I_k\big).
\]
At $q=3/2$, the first binomial sums give
\[
 \begin{array}{ll}
 0.2426<I_0<0.2427, & 0.0557<I_1<0.0558,\\
 0.0219<I_2<0.0220, & 0.0113<I_3<0.0114 .
 \end{array}
\]
These bounds follow from \eqref{eq:binomial} by enclosing each square root between consecutive multiples of $10^{-8}$ and checking the endpoints by squaring. In particular $I_3>I_2/2$, so the preceding recurrence and induction yield $I_k>0$ for every $k$.
\end{proof}

We next construct families whose James constants nearly attain the bound in Lemma~\ref{lem:binomial}. Each layer of the construction has constant multiplicity.

\begin{lemma}[Families with prescribed multiplicities]\label{lem:layers}
Let $w_k\ge0$ be finitely supported on positive integers with $\sum w_k>0$. For $n\ge\max\{k:w_k>0\}$ assign measure $w_k/\binom nk$ to each $k$-element subset, where $F_i$ consists of the subsets of $\{1,\ldots,n\}$ that contain $i$. Then
\[
 \limsup_{n\to\infty} J(\F)^q
 \le \frac{\sum_k w_k k^q}{\sum_k w_k\E K_k^q}.
\]
\end{lemma}
\begin{proof}
Fix nonnegative vectors $a,b$, not both zero, with disjoint supports. Draw a uniform index $I$ and put $X=a_I$, $Y=b_I$, $Z=X+Y$. For independent copies indexed by $\ell$, define $S_k(X)=\sum_{\ell=1}^k X_\ell$ and similarly for $Y,Z$.

\emph{Sampling with replacement.}
We first show
\begin{equation}\label{eq:samplemoment}
 \E[S_k(X)^q+S_k(Y)^q]\ \ge\ r_k\,\E S_k(Z)^q,\qquad
 r_k=\frac{2\E K_k^q}{k^q}.
\end{equation}
Let $\varphi_X(t)=\E e^{-tX}$ and similarly for $Y,Z$. By disjointness, $\varphi_X+\varphi_Y=1+\varphi_Z$, so
\[
 \varphi_X^k+\varphi_Y^k\ge2\big((1+\varphi_Z)/2\big)^k .
\]
Apply the integral formula in the proof of Lemma~\ref{lem:convexseq}; the constant and linear terms agree on both sides. The resulting lower bound is
\[
 2\E\Big(\sum_{\ell=1}^k\eta_\ell Z_\ell\Big)^q,
\]
where the fair Bernoulli variables $\eta_\ell$ are independent of each other and of the samples. Conditional on $Z_\ell$ and on $\sum\eta_\ell=l$, Jensen's inequality gives the lower bound $2(l/k)^q S_k(Z)^q$. This proves \eqref{eq:samplemoment}.

Next both $r_k$ and $f_k=\E(S_k(Z)/k)^q$ are nonincreasing: average the $k$-term means obtained by omitting one of $k+1$ observations and apply Jensen's inequality. Their covariance with respect to weights proportional to $w_k k^q$ is nonnegative. Thus
\[
 \frac{\sum_k w_k\E[S_k(X)^q+S_k(Y)^q]}{\sum_k w_k\E S_k(Z)^q}
 \ \ge\
 \frac{\sum_k w_k k^q r_k}{\sum_k w_k k^q}.
\]

\emph{Sampling without replacement.}
The same estimate holds up to an additive $O(1/n)$ independent of the vectors. For $k=1$ the comparison is exact. For $k\ge2$, the probability of a repeated index is $O_k(1/n)$. Conditional on a repeat, every coordinate draw is uniform; the same is true conditional on no repeat. Both conditional $q$th moments of the sum for $Z$ are bounded by $k^q\E Z^q$, and the unconditional moment is bounded below by $k\E Z^q$. The numerator satisfies the same error estimate since
\[
 S_k(X)^q+S_k(Y)^q\le S_k(Z)^q.
\]
The support of the weights is fixed, so the error in the ratio is $O(1/n)$.

Without replacement the left side equals $(N_q(a)^q+N_q(b)^q)/N_q(a+b)^q$. Its infimum is $1/Q$ by \eqref{cuts} and homogeneity. The conclusion follows from $J^q\le2Q$ in Lemma~\ref{cut}.
\end{proof}

\begin{revision}
The next lemma constructs a partition from weights on individual sets. In Theorem~\ref{th:poly} the weights will come from a Jacobian. Let $\F=(F_i)_{i=1}^N$ have common measure $v\in(0,\infty)$ and put $\E_i g=v^{-1}\int_{F_i}g$. For $d\ge2$ and $q=1+1/d$, define $\chi_j(\F,\lambda)$ by \eqref{eq:chi} with $F_i$ in place of $T_i$ and exponent $q$ in \eqref{eq:coefficient}.

\begin{lemma}[Partitions from local weights]\label{lem:localweights}
Fix $2^{1/q}<j<2$. Let $w_i$ be positive on $F_i$ and zero elsewhere, with $\sum_i w_i\le W$ almost everywhere. Put $h_i=w_i^{-1/d}$ on $F_i$. Suppose that $W,R_0\ge1$ and
\begin{equation}\label{eq:wtail}
 h_i\le R_0,\qquad \E_i\one_{\{h_i>s\}}\le C_0/s \quad(s>0).
\end{equation}
For $R_0^{-1}\le\lambda\le1$ one has
\[
 \chi_j(\F,\lambda)\lesssim_{d,j,C_0}
 W\lambda^{-d}\big[1+\log(\lambda R_0)\big]^d.
\]
At $\lambda=1$, the assumption $\sup_i\E_i h_i\le H_0$ in place of \eqref{eq:wtail} gives $\chi_j(\F,1)\lesssim_{d,j}1+WH_0^d$.
\end{lemma}
\begin{proof}
Put $L_\lambda=1+\log(\lambda R_0)$ and define, on $F_i$,
\[
 r_i=\max\{h_i,1/\lambda\},\qquad a_i=h_i^d r_i^{1-d}.
\]
The distribution bound in \eqref{eq:wtail} gives
\begin{equation}\label{eq:localtrunc}
 \E_i a_i\lesssim L_\lambda,\qquad
 \E_i(\one_{Y_i} r_i)\lesssim \theta_i/\lambda+L_\lambda,
 \qquad \theta_i=|Y_i|/v\ge\lambda.
\end{equation}
Indeed, the contribution of $h_i\le1/\lambda$ to $\E_i a_i$ is at most
$C_0d\lambda^{d-1}\int_0^{1/\lambda}s^{d-2}\dd s=O_{d,C_0}(1)$.
Above the cutoff, both integrands are bounded by $h_i$ and its contribution is $O_{C_0}(L_\lambda)$.

Set $M_{ii}=0$ and $M_{ik}=\E_i(a_i w_k)$ for $k\ne i$. Each row sum is $O(WL_\lambda)$. Apply the matrix partition lemma in \cite[Lemma~3]{GKP} after dividing by the largest row sum, using $K$ equal proportions. If all entries vanish, any colouring works. Writing $k\sim i$ for indices of the same colour, we obtain
\[
 S_i=\sum_{k\sim i,\,k\ne i}w_k,\qquad
 \E_i(a_i S_i)=\sum_{k\sim i}M_{ik}\lesssim WL_\lambda/K .
\]
The colours have been chosen before the sets $Y_i$. Since $h_i=a_i^{1/d}r_i^{1-1/d}$, H\"older and \eqref{eq:localtrunc} give
\[
 \frac{\E_i(\one_{Y_i}h_i S_i^{1/d})}{\theta_i}
 \le \frac{(\E_i(a_i S_i))^{1/d}(\E_i(\one_{Y_i}r_i))^{1-1/d}}{\theta_i}
 \lesssim\frac{W^{1/d}L_\lambda}{\lambda K^{1/d}} .
\]
Within one class $I$, weighted H\"older gives, for $b_i\ge0$,
\[
 \left(\sum_{i\in I} b_i\one_{Y_i}\right)^q
 \le\sum_{i\in I} b_i^q\one_{Y_i}(1+S_i/w_i)^{1/d}
 \le\sum_{i\in I} b_i^q\one_{Y_i}(1+h_i S_i^{1/d}).
\]
Each summand is evaluated only on $Y_i$. Choose $K$ large enough that the preceding average is at most $j^q/2-1$. Taking $b_i=|x_i||Y_i|^{-1/q}$ and integrating yields
\[
 \sum_{i\in I}|x_i|^q\le\|x\|_{X(Y_I)}^q\le(j^q/2)\sum_{i\in I}|x_i|^q.
\]
Now \eqref{eq:scalar} gives $J(X(Y_I))\le j$. For the final assertion set $a_i=r_i=h_i$ and $Y_i=F_i$. The same argument bounds the average by $O(W^{1/d}H_0/K^{1/d})$.
\end{proof}
\end{revision}

\section{Main results}\label{sec:main}

We first study centred tubes with $2^{2/3}<j<2$. Recall that the partition in \eqref{eq:chi} must work for all shadings of density at least $\lambda$.

\begin{theorem}[Centred tubes]\label{th:bush}
Take the unit segments centred at zero on $x=tu$, with $(x,t)\in\R^2\times\R$, slopes $u\in[-1/20,1/20]^2$ separated by at least $\delta$, and $N\ge c_0\delta^{-2}$ for a fixed $c_0>0$. Then
\begin{equation}\label{eq:sharpchi}
 \chi_j(\T,\lambda)\asymp_{j,c_0}
 \lambda^{-2}\log^2(1+\lambda/\delta).
\end{equation}
The upper bound needs no assumption on the cardinality.
\end{theorem}
\begin{proof}
\textit{Lower bound.}
Choose $Y_i$ of measure $\lambda v$ containing the disks $|x-tu_i|\le\delta$ for $0\le t\le\lambda/4$. These disks lie in $T_i$, and their total volume is at most $\lambda v$.

At height $t$, let $m_t$ be the sum of the disk indicators. Its integral is $N\pi\delta^2$ and its support lies in a disk of radius $O(t+\delta)$. H\"older's inequality yields
\[
 \int_{\R^2} m_t^{3/2}\gtrsim
 \frac{(N\delta^2)^{3/2}}{t+\delta}.
\]
Integrating in $t$ gives
\[
 \int\left(\sum_i\one_{Y_i}\right)^q
 \gtrsim (N\delta^2)^{3/2}\log(1+\lambda/\delta).
\]
If the partition has $K$ admissible classes, H\"older across classes and Lemma~\ref{lem:moment} give the opposite estimate
\[
 \int\Big(\sum_i\one_{Y_i}\Big)^q\le\sqrt K\,c_j^{-1}N\lambda v.
\]
The lower bound follows from $N\ge c_0\delta^{-2}$, including the case $\lambda\le\delta$.

\textit{Upper bound.} Put $\eta=j^q/2-1$ and
\[
 \alpha=A\,\frac{\delta}{\lambda}\log(1+\lambda/\delta)
\]
for a sufficiently large $A$ depending only on $j$. Since $\alpha\ge\delta$, the graph joining pairs at slope distance less than $\alpha$ admits a greedy colouring with at most $C(\alpha/\delta)^2$ colours, by planar packing.

Fix a colour class $I$ with at least two members; singletons already work. Then $\alpha<1$. Write $m_I=\sum_{i\in I}\one_{T_i}$. At points of $T_i$, $i\in I$, with $t\ne0$, we have
\[
 m_I\le C\min\{\alpha^{-2},(1+\delta/(\alpha |t|))^2\},
 \qquad m_I=1\quad\text{if } |t|>4\delta/\alpha .
\]
Indeed all contributing slopes lie within $2\delta/|t|$ of $x/t$. As each section of $T_i$ has area $O(\delta^2)$, splitting the time integral at $\delta$ gives
\[
 \frac1v\int_{T_i}(\sqrt{m_I}-1)
 \lesssim \frac{\delta}{\alpha}\log(2/\alpha)\le\eta\lambda.
\]
Here $\alpha<1$ with $A\ge2$ implies $\lambda/\delta>1$ and hence $\log(2/\alpha)\lesssim\log(1+\lambda/\delta)$. Taking $A$ large yields the final inequality.

For any allowed shadings the average of $\sqrt{m_I}$ on $Y_i$ is at most $1+\eta$. Pointwise H\"older on the active terms and integration yield
\[
 \sum |z_i|^q\le\|z\|_{X(Y_I)}^q\le (1+\eta)\sum |z_i|^q.
\]
The scalar sign inequality now gives $J(X(Y_I))^q\le 2(1+\eta)=j^q$. This proves \eqref{eq:sharpchi}.
\end{proof}

\begin{revision}
We now turn to general nonnegative functions, using \eqref{norm} and \eqref{parameters}. The key is to choose edge weights from a maximizing vector of \eqref{norm}; this makes a list colouring control every subsequent restriction. Related matrix partition and colouring results appear in \cite{Alon,GKP}.

\begin{theorem}[Sharp partition bounds with prescribed colour lists]\label{th:list}
Let $1<q\le2$, $2^{1/q}<j<2$ and $0<\lambda\le1$. For every finite nonempty family of normalized nonnegative functions $f_i\in L^q(\mu)$,
\begin{equation}\label{main}
 \left(\frac{1-\kappa}{C}\right)^{p-1} B
 \le\chi_j^+(f,1)\le\chi_j^+(f,\lambda)
 \le \max\left\{1,\left\lceil\frac{B-1}{(\kappa\lambda)^{p-1}}\right\rceil\right\}.
\end{equation}
Let $K$ denote the right-hand side of \eqref{main}. If each index is assigned a list of $K$ distinct colours, one can choose a colour from each list so that every colour class is admissible. The coefficient of $B$ on the left and the coefficient of $B-1$ inside the ceiling on the right are optimal over normalized nonnegative families, even for indicators of sets of measure one.
\end{theorem}

\begin{proof}[Proof of the upper bound in Theorem~\ref{th:list}]
\textit{Choice of weights.}
Join two indices if their functions are simultaneously positive on a set of positive measure. On each connected component choose a nonnegative maximizer $a$ in \eqref{norm}. Every entry is positive: otherwise, at a zero entry adjacent to the support, the numerator has positive first variation while the denominator has zero first variation.

Assemble the component vectors and let
\[
 G=\sum_i a_i f_i,\qquad w_i=\frac{a_i f_i}{G}\quad\text{on }\{G>0\},
 \qquad \E_i F=\int F f_i^q\dd\mu .
\]
The Euler equations give
\[
 \E_i w_i^{-r}=\frac{1}{a_i^r}\int f_iG^r=A_i\le A
\]
where $A_i$ is the component maximum. Expressions with $w_i$ in a denominator are used only on $\{f_i>0\}$.

Set $M_{ii}=0$ and $M_{ik}=\E_i(w_k w_i^{-r})$ for $k\ne i$. The resulting edge weights are symmetric:
\[
 a_i^q M_{ik}=a_i a_k\int_{\{G>0\}}f_i f_k G^{r-1}=a_k^q M_{ki}.
\]
Jensen's inequality for $x\mapsto x^{-(1-r)/r}$ applied to $w_i^{-r}$ gives
\[
 \sum_k M_{ik}=\E_i(w_i^{-r}-w_i^{1-r})
 \le A-A^{-(1-r)/r}.
\]

\textit{Choice of colours.}
Among the list colourings choose one minimizing the total weight of monochromatic unordered edges. For $i$ in a colour class $I$, recolouring cannot decrease this sum. Comparison with the average over the list of $i$ yields
\[
 \sum_{k\in I}M_{ik}\le\frac{A-A^{-(1-r)/r}}{K}.
\]
Write $W=\sum_{k\in I}w_k$. By H\"older,
\begin{equation}\label{weighted}
 \E_i\left(\frac{W-w_i}{w_i}\right)^r
 \le\left(\sum_{k\in I}M_{ik}\right)^r A^{1-r}
 \le\left(\frac{B-1}{K}\right)^r\le\kappa\lambda .
\end{equation}
In the first inequality we use the factorization
\[
 (W-w_i)^rw_i^{-r}=\big((W-w_i)w_i^{-r}\big)^r(w_i^{-r})^{1-r},
\]
interpreted directly when $r=1$.

\textit{Control of the James constant.}
Now take any allowed restrictions and write $h_i=g_i/\|g_i\|_q$. For nonnegative vectors $u,v$ with disjoint supports $P,R$ in $I$, set
\[
 s=\sum_{i\in P}u_i h_i,\quad t=\sum_{i\in R}v_i h_i,
 \qquad L=\sum_{i\in P} w_i,\quad D=\sum_{i\in R} w_i .
\]
Where $st>0$, weighted H\"older and the arithmetic-geometric mean inequality give
\[
 \begin{aligned}
 2(st)^{q/2}
 &\le (D/L)^r s^q+(L/D)^r t^q\\
 &\le\sum_{i\in I}(u_i^q+v_i^q)h_i^q
       \left(\frac{W-w_i}{w_i}\right)^r .
 \end{aligned}
\]
Indeed, weighted H\"older gives
\[
 s^q\le L^r\sum_{i\in P}u_i^qh_i^q w_i^{-r},
 \qquad D\le W-w_i\quad(i\in P),
\]
with the corresponding estimate for $t$. The bound for $2(st)^{q/2}$ is valid everywhere, with zero summands where $h_i=0$.

Integrate \eqref{cross}, using $h_i^q\le f_i^q/\lambda$ and \eqref{weighted}, to obtain
\[
 \begin{aligned}
 N_h(u+v)^q-N_h(u)^q-N_h(v)^q
 &\le b\kappa\sum_i(u_i^q+v_i^q)\\
 &\le \eta\big(N_h(u)^q+N_h(v)^q\big).
 \end{aligned}
\]
Lemma~\ref{cut} now yields $J(X_h)^q\le2(1+\eta)=j^q$, uniformly in the restrictions. Taking identical lists gives the stated upper bound on the number of classes.
\end{proof}

\begin{proof}[Lower bound and sharpness in Theorem~\ref{th:list}]
\textit{Lower bound.}
Suppose $J(X_f)\le j$ on a single class. With arbitrary nonnegative coefficients, use the notation of Lemma~\ref{split}. The imbalance $z$ is nondecreasing in each sign, with positive signs assigned to $s$. Average \eqref{tangent} and apply Lemma~\ref{scalar} pointwise with $U=z/C$ and $w_i=a_i f_i/G$ to get
\[
 c\int G^q\le C\int G^q+Cb\sum_i a_i^q,\qquad
 A\le \frac{C}{1-\kappa}.
\]
Here $c-C=b(1-\kappa)$. For a partition into $k$ admissible classes, H\"older across classes gives $A\le k^r C/(1-\kappa)$. Raising this to the power $1/r=p-1$ proves the lower bound in \eqref{main}. Monotonicity in $\lambda$ is immediate.

\textit{Sharpness.}
Let $f_i$ be the indicators of $N$ sets of measure one in a nonatomic space. The sets have a common part of measure $\rho$ and pairwise disjoint private parts. Then
\[
 N_f(x)^q=(1-\rho)\|x\|_q^q+\rho\|x\|_1^q,\qquad
 A=1-\rho+\rho N^r .
\]
For even $N$ we claim
\begin{equation}\label{core}
 J^q/2=Q=1+b\,\frac{\rho(N/2)^r}{1-\rho+\rho(N/2)^r}.
\end{equation}
To see this, consider disjoint nonnegative vectors with support sizes $k,l>0$ and sums $s,t$. Using \eqref{cross}, the excess in the numerator of the disjoint quotient over its denominator is at most $2b\rho(st)^{q/2}$. The denominator is at least
\[
 \begin{aligned}
 &[(1-\rho)k^{-r}+\rho]s^q+[(1-\rho)l^{-r}+\rho]t^q\\
 &\hspace{2em}\ge 2[(1-\rho)(N/2)^{-r}+\rho](st)^{q/2},
 \end{aligned}
\]
by $kl\le(N/2)^2$. Constant vectors on two equal halves attain equality after normalization, proving \eqref{core}.

For the lower coefficient in \eqref{main}, choose
\[
 \frac{\rho}{1-\rho}=\frac{\kappa(2/N)^r}{1-\kappa}.
\]
Then $J=j$ and $\chi_j^+(f,1)=1$, while $A\to C/(1-\kappa)$.

For the upper coefficient, fix $\kappa\lambda<\rho<\lambda$. Retain the common part and $\lambda-\rho$ of each private part. By \eqref{core} with two sets, any two normalized retained indicators have $J^q/2=1+b\rho/\lambda>C$. Hence $\chi_j^+(f,\lambda)=N$, even if only restrictions to subsets are allowed. Letting $N\to\infty$ and then $\rho\downarrow\kappa\lambda$ gives
\[
 \frac{N-1}{B-1}\longrightarrow(\kappa\lambda)^{-1/r}
\]
in this iterated limit, which proves the second optimality claim.
\end{proof}

The bounds in \eqref{main} and the list assertion extend to arbitrary index sets with finite $B$, defined as the supremum over finite subfamilies. Indeed, in the product of the finite colour lists the closed conditions from all finite subfamilies have the finite intersection property. A colouring in their intersection works for every restriction and passes to the completed coefficient spaces by density. Conversely, a finite admissible partition bounds $B$ on every finite subfamily.

The extension cannot hold in all Banach lattices. For example, the coordinate vectors of $\ell_\infty$ define a contraction from $\ell^q$, but every pair generates $\ell_\infty^2$, with James constant two.

We return to $q=3/2$. For a family of complete tubes, the bounds take the form
\begin{equation}\label{eq:partitionbound}
 \begin{aligned}
 \max\left\{\Phi(j,1)R,\left(\frac{1-\kappa}{C}\right)^2 B\right\}
 &\le\chi_j(\T,1)\le\chi_j(\T,\lambda)\\
 &\le\max\left\{1,\left\lceil\frac{B-1}{\kappa^2\lambda^2}\right\rceil\right\}.
 \end{aligned}
\end{equation}
The terms involving $B$ follow by taking normalized indicators in Theorem~\ref{th:list}. For the remaining bound, restrict the partition to any subfamily $I$. Since the James bound passes to coordinate subspaces,
\[
 \Phi(j,1)v|I|\le\chi_j(\T,1)\left|\bigcup_{i\in I}T_i\right|.
\]
Now apply \eqref{eq:R}. The list assertion continues to hold for all shadings. Sharpness of the two coefficients in \eqref{main} concerns general functions and measurable sets.

At $j_*=(5/2)^{2/3}$ we have $\kappa=(1+\sqrt2)/4$, and hence
\[
 \frac{(3-\sqrt2)^2}{25}B\le\chi_{j_*}(\T,1)
 \le\chi_{j_*}(\T,\lambda)
 \le\max\left\{1,\left\lceil16(\sqrt2-1)^2\frac{B-1}{\lambda^2}\right\rceil\right\}.
\]
Thus the coefficients of $B$ and $(B-1)/\lambda^2$ are approximately $0.10059$ and $2.74517$.

For comparison, \eqref{variance} gives the lower coefficient $c_{j_*}^2=0.08266\ldots$. In fact, throughout $2^{2/3}<j<2$,
\[
 \frac{1-\kappa}{C}=\frac{(2/j)^{3/2}-1}{\sqrt2-1}>c_j,
\]
since $j^3<4(1+(j-1)^3)$ by strict convexity.

For the upper coefficients, let $W$ be the sum of the weights of one colour as in \eqref{weighted}. Estimating the entire norm by weighted H\"older gives
\[
 N_h(x)^q\le\sum_i |x_i|^q\int h_i^q(W/w_i)^{1/2}
 \le \left(1+\lambda^{-1}\sqrt{(B-1)/K}\right)\sum_i |x_i|^q,
\]
where $i$ runs over the class and we use $\sqrt{1+t}\le1+\sqrt t$. Together with \eqref{eq:scalar}, this gives the sufficient bound $K\ge(B-1)/(\eta\lambda)^2$. Estimating only the mixed term by \eqref{cross} instead replaces the coefficient $\eta^{-2}$ by $(\sqrt2-1)^2\eta^{-2}$, reducing it from $16$ to $16(\sqrt2-1)^2$ at $j_*$.
\end{revision}

For the criterion in the abstract we need only the complete tubes in \eqref{eq:chi}. To measure the volume of their shadings, put
\begin{equation}\label{eq:indicator}
 V(\T)=\sup_{0<|E|<\infty}
 \frac{v}{|E|}\sum_i\left(\frac{|E\cap T_i|}{v}\right)^3
 =\sup_{|\bigcup_iY_i|>0}\frac{v\sum_i\theta_i^3}{|\bigcup_iY_i|}.
\end{equation}
The equality follows by taking $Y_i=E\cap T_i$ in one direction and $E=\bigcup_iY_i$ in the other. In particular $1\le V(\T)\le B$.

\begin{corollary}[James constant criterion]\label{cor:criterion}
Let $j_*=(5/2)^{2/3}$. For every family of $N$ tubes,
\begin{equation}\label{eq:indicatorgap}
 V(\T)\le B\asymp\chi_{j_*}(\T,1)
 \lesssim V(\T)\log^2(2N).
\end{equation}
The power two is optimal, even for centred tubes with directions on a regular grid.

For families of distinct tubes satisfying \eqref{eq:rect} with $H=100$, the following two uniform estimates are equivalent.
\begin{align*}
 &\left|\bigcup_iY_i\right|\gtrsim_\eps\delta^\eps\lambda^3Nv
 \quad\text{whenever } |Y_i|\ge\lambda v,\quad 0<\lambda\le1,\quad\text{for every }\eps>0,\\
 &\chi_{j_*}(\T,1)\lesssim_\eps\delta^{-\eps}\quad\text{for every }\eps>0.
\end{align*}
\end{corollary}
\begin{proof}
\textit{Comparison of constants.}
At $\lambda=1$, \eqref{eq:partitionbound} gives $B\asymp\chi_{j_*}(\T,1)$. To bound $B$, normalize $\|f\|_3=1$ and write $m_i f=v^{-1}\int_{T_i}|f|$. Set
\[
 a=(Nv)^{-1/3},\qquad b=N^{1/6}v^{-1/3}.
\]
The parts of $|f|$ below $a$ and above $b$ each contribute at most one to $(v\sum_i(m_i f)^3)^{1/3}$. Indeed, the first part is bounded by $a$ and the second has $L^1$ norm at most $b^{-2}=av$.

Split the remaining range into $O(\log(2N))$ dyadic levels $E_k$, where $a_k\le |f|<2a_k$. By Minkowski, \eqref{eq:indicator} and H\"older,
\[
 \left(v\sum_i(m_i f)^3\right)^{1/3}
 \le 2+2V(\T)^{1/3}\sum_k a_k|E_k|^{1/3}
 \lesssim V(\T)^{1/3}\log^{2/3}(2N),
\]
since $\sum_k a_k^3|E_k|\le1$. This proves \eqref{eq:indicatorgap}.

\textit{Optimality of the logarithm.}
Take $N=M^2$ tubes centred at the origin with slopes $50\delta\{0,\ldots,M-1\}^2$, where $M\delta\le10^{-4}$. On $.45\le|t|\le.49$ their sections contain disjoint disks of radius $\delta$ centred at $tu$ for the respective slopes $u$. Thus a prism containing $k$ tubes has volume at least $.08k\pi\delta^2$, which implies \eqref{eq:rect} with $H=100$.

Let $m(x,t)=\sum_i\one_{T_i}(x,t)$. For $t\ne0$, all contributing slopes lie within $2\delta/|t|$ of $x/t$. Hence
\[
 m(x,t)\lesssim\min\{N,|t|^{-2}\}.
\]
Each tube meets $|t|\le r$ in volume $O(rv)$, so at least half of $Y_i$ lies where $|t|\ge c\theta_i$ for a small absolute $c>0$. Consequently,
\[
 v\sum_i\theta_i^3\lesssim\sum_i\int_{Y_i}t^2\dd x\dd t
 \le\int_{\cup_iY_i}t^2m(x,t)\dd x\dd t\lesssim\left|\bigcup_iY_i\right|.
\]
Thus $V(\T)\lesssim1$.

For $0\le t\le1/4$ each section contains a disk of radius $\delta$, and the union of the sections lies in a disk of radius $C\delta(1+Mt)$. By H\"older,
\[
 \int_{\R^2}m(x,t)^{3/2}\dd x
 \gtrsim\frac{(N\delta^2)^{3/2}}{\delta(1+Mt)} .
\]
Integration in $t$ gives $\int m^{3/2}\gtrsim Nv\log(2N)$. Taking all coefficients equal to one in \eqref{eq:dualsetup} and using \eqref{eq:duality} yields $B\gtrsim\log^2(2N)$. Together with \eqref{eq:indicatorgap} this gives $\chi_{j_*}(\T,1)\asymp\log^2(2N)$ on the same grid.

\textit{Equivalence under the rectangular hypothesis.}
The partition estimate implies the volume estimate by \eqref{eq:indicator} and \eqref{eq:indicatorgap}. Conversely, order $s_i=|E\cap T_i|/v$ decreasingly. Every subfamily satisfies the rectangular hypothesis. Applying the volume estimate with loss $\eps/2$ to the first $k$ tubes at $\lambda=s_k>0$ gives
\[
 kv s_k^3\lesssim_\eps\delta^{-\eps/2}|E|.
\]
Summing the resulting bounds for $v s_k^3$ gives $V(\T)\lesssim_\eps\delta^{-\eps/2}\log(2N)$. The enclosing cube in \eqref{eq:rect} gives $N\le400\delta^{-2}$, so \eqref{eq:indicatorgap} yields the partition estimate, absorbing $\log^3(2N)$ into the remaining loss.
\end{proof}

We now determine the optimal volume fraction in \eqref{eq:infimum} for each threshold and retained proportion. Recall the piecewise linear function $D_j$ and the constant $\eta_j$ in \eqref{eq:binomial}.

\begin{theorem}[Exact volume bound at exponent $3/2$]\label{th:exact}
Let $2^{2/3}\le j<2$ and $0<\lambda\le1$. There is a unique $h_*\ge1$ satisfying the first equality below. It determines the optimal volume fraction by the second equality.
\begin{equation}\label{eq:exactvol}
 D_j(h_*)=\eta_j\frac{1-\lambda}{\lambda}\,h_*,\qquad
 \Phi(j,\lambda)=\frac{\lambda}{h_*}.
\end{equation}
The infimum in \eqref{eq:infimum} is unchanged if the $F_i$ have equal measure and $|E_i|=\lambda|F_i|$ for every $i$.
\end{theorem}
\begin{proof}
Since $D_j(0)=0$ and $D_j(1)=-\eta_j$, Lemma~\ref{lem:convexseq} makes $D_j(x)/x$ strictly increasing on $[1,\infty)$. It tends to infinity for $j<2$, because $K_k/k\to1/2$ in probability and $0\le K_k/k\le1$. This proves existence and uniqueness in \eqref{eq:exactvol}.

\textit{Lower bound.}
Write
\[
 m=\sum_i\one_{F_i},\quad E=\bigcup_i E_i,\qquad
 W_0=\int_E m\ge\lambda S_{\F},\quad h=\frac{W_0}{|E|}\ge1 .
\]
By Lemma~\ref{lem:binomial}, the bound $D_j(m)\ge-\eta_j m$ and Jensen's inequality,
\[
 |E|D_j(h)\le \int_E D_j(m)\le \eta_j(S_{\F}-W_0).
\]
It follows that $D_j(h)/h\le \eta_j(1-\lambda)/\lambda$, hence $h\le h_*$ and $|E|\ge\lambda S_{\F}/h_*$.

\textit{Sharpness.}
Use the families in Lemma~\ref{lem:layers}. When $\eta_j=0$, we have $h_*=1$ and take disjoint sets of equal measure with proportion $\lambda$ retained.

Otherwise, normalize $S_{\F}=1$ and put $k=\lfloor h_*\rfloor$, $\theta=h_*-k$. Use the following layers:
\[
 \begin{array}{ccc}
 \text{Multiplicity}&\text{Measure}&\text{Retained}\\
 k&\lambda(1-\theta)/h_*&\text{Yes}\\
 k+1&\lambda\theta/h_*&\text{Yes}\\
 1&1-\lambda&\text{No}
 \end{array}
\]
By symmetry, each of the $n$ sets has measure $1/n$ and each retained set has measure $\lambda/n$. If layers have the same multiplicity, keep them on separate copies of the underlying set and add their measures in $N_q$. The weights satisfy
\[
 \sum_l w_l D_j(l)=\frac{\lambda}{h_*}D_j(h_*)-(1-\lambda)\eta_j=0 .
\]
To make this strict, replace a fraction $\eps>0$ of the retained layers by retained singleton mass $\eps\lambda$, preserving the total incidence mass. The sum decreases by $\eps \eta_j$. Lemma~\ref{lem:layers} now ensures $J\le j$ for all sufficiently large $n$. First take $n$ large and then let $\eps\downarrow0$. The retained volume approaches $\lambda/h_*$, as required.
\end{proof}

For the threshold $j_*=(5/2)^{2/3}$ write $D=D_{j_*}$. The binomial sums give $D(3)=-0.01679563\ldots$ and $D(4)=0.22575430\ldots$. Thus
\begin{equation}\label{eq:threshold}
 c_*=\Phi(j_*,1)=\frac{D(4)-D(3)}{3D(4)-4D(3)}
 =0.3258129084\ldots .
\end{equation}
Combining \eqref{eq:threshold} and \eqref{eq:partitionbound} gives $\chi_{j_*}(\T,1)\ge c_*R$. For comparison, Lemma~\ref{lem:moment} gives $c_{j_*}R$ with $c_{j_*}=0.287509\ldots$. The optimality of $c_*$ concerns the single-class volume inequality for measurable sets.

For $j=j_*$ and $\lambda=1$, we may arrange that almost every point of each approximating union belongs to exactly three or four sets. Indeed $D(3)<0<D(4)$, so moving a small amount of incidence mass from multiplicity four to three gives the required strict inequality.

\begin{revision}
The supporting line through $D(3)$ and $D(4)$ also controls all other multiplicities. Set
\[
 a=D(4)-D(3),\qquad h=3D(4)-4D(3),\qquad c_*=a/h .
\]
By Lemma~\ref{lem:convexseq} the line $ak-h$ lies strictly below $D(k)$ at every positive integer other than $3,4$. Since $D(k)/k^q\to1-(j_*/2)^q>0$, some absolute $\xi>0$ satisfies
\begin{equation}\label{line}
 D(k)\ge ak-h+\xi k^q\one_{\{k\notin\{3,4\}\}}\qquad(k\ge1).
\end{equation}
Integrate over the union and use Lemma~\ref{lem:binomial}. For $J\le j_*$ we obtain
\[
 \xi\int_{\{m\ge1,\ m\notin\{3,4\}\}}m^q
 \le h S_{\F}\big(u(\F)-c_*\big).
\]
Thus near equality controls the entire $q$th moment outside multiplicities three and four.
\end{revision}

The exact profile also applies when only the average retained density is known. The supporting line at the segment from $k$ to $k+1$ is
\[
 D_j(x)\ge a_kx-b_k\quad(x\ge0),\qquad
 a_k=D_j(k+1)-D_j(k),\quad b_k=ka_k-D_j(k)>0,
\]
for each $k\ge1$. Using the segment containing $h_*$ in \eqref{eq:exactvol} gives
\[
 \Phi(j,\lambda)=\max_{k\ge1}\frac{a_k\lambda-\eta_j(1-\lambda)}{b_k}.
\]
In particular $\Phi$ is convex in $\lambda$ and extends continuously to zero with value zero.

\begin{corollary}[Average retained density]\label{cor:retained}
Let $2^{2/3}\le j<2$. Suppose the $F_i$ admit a partition into $r$ classes, each with James constant at most $j$ at exponent $3/2$. Then for every $E_i\subseteq F_i$,
\[
 \left|\bigcup_i E_i\right|\ \ge\ \frac{S_{\F}}{r}\,
 \Phi\left(j,\frac{\sum_i|E_i|}{S_{\F}}\right).
\]
For $j=j_*$ and $1/(1+D(4))\le\lambda\le1$, the profile is
\[
 \Phi(j_*,\lambda)=
 \frac{\lambda(D(4)-D(3))-(1-\lambda)/4}{3D(4)-4D(3)} .
\]
\end{corollary}
\begin{proof}
Apply Theorem~\ref{th:exact} within each class. Average the resulting bounds with weights given by the class incidence masses divided by $S_{\F}$. Convexity, together with the bound of $r$ times the full retained volume on the sum of the class union measures, gives the first assertion.

For $j=j_*$ we have $\eta_j=1/4$ and $D(3)<0$. The condition $h_*\le4$ is equivalent to $(1-\lambda)/\lambda\le D(4)$. Hence the segment from $3$ to $4$ gives the stated formula.
\end{proof}

Theorem~\ref{th:exact} uses only a restricted family of James tests. For a nonempty index set $I$, let $\one_I\in\R^n$ be its indicator vector and put $u_I=\one_I/N_q(\one_I)$. It suffices to assume
\begin{equation}\label{restricted}
 N_q(u_I+u_{I^c})\le j
 \qquad(\varnothing\ne I\subsetneq\{1,\ldots,n\}).
\end{equation}
Indeed, these are precisely the tests used in Lemma~\ref{lem:binomial}. The optimal value of $\Phi(j,\lambda)$ is unchanged under this relaxation, since the examples for the reverse bound satisfy the full James condition.

The examples in Theorem~\ref{th:exact} can be realized as shadings of distinct tubes satisfying \eqref{eq:rect} with $H=100$. For $n$ sets choose $n$ slopes in the centred grid of Corollary~\ref{cor:criterion} with $M=\lceil\sqrt n\rceil$ and $M\delta\le10^{-4}$.

Every tube contains the ball of radius $\delta$ about zero. Rescale all atom measures by a common factor to fit in this ball, and realize the atoms as disjoint measurable pieces, preserving all incidences. The volume ratios and the James constant are unchanged.

Here the $F_i$ are themselves shadings. {\revcolor Section~\ref{sec:gap} shows that complete tubes cannot approach the same infimum at $j_*$.}

\begin{revision}
We next consider the directional problem in arbitrary dimension. In this setting the centres may lie anywhere in $\R^n$. Fix $n\ge2$, $p=n$, $d=n-1$ and $q=n/d$. A complete $\delta$-tube is the closed $\delta$-neighbourhood of a unit line segment in $\R^n$. Its volume is $v\asymp_n\delta^d$ for $0<\delta<1/100$. Use $f_i=v^{-1/q}\one_{T_i}$. Then
\[
 B(\T)=\sup_{\|h\|_n=1}v\sum_i
 \left(\frac1v\int_{T_i}|h|\right)^n.
\]
As in \eqref{eq:chi}, we allow only restrictions to measurable $Y_i\subseteq T_i$ with $|Y_i|\ge\lambda v$ when defining $\chi_j(\T,\lambda)$. The bounds in \eqref{main} and the list assertion apply to these restrictions. The lower estimate uses only complete tubes. A convenient threshold in all dimensions is
\[
 j_n=\left(2\left[1+\frac{1+\sqrt2}{4}(2^{1/d}-1)\right]\right)^{1/q}.
\]
Equivalently, choose $\kappa=(1+\sqrt2)/4$ in the definition of $j$. This gives $j_3=j_*$.

\begin{theorem}[Directional characterization in dimension $n$]\label{K}
Let $\mathcal K_\delta h(e)$ be the supremum of averages of $|h|$ over complete tubes parallel to $e$, with arbitrary centres. Let $\mathcal X_j(\delta)$ be the supremum of $\chi_j(\T,1)$ for finite families with $\delta$-separated unoriented directions and arbitrary centres. For every fixed $2^{1/q}<j<2$,
\[
 \|\mathcal K_{\delta/3}\|_{L^n(\R^n)\to L^n(S^{n-1})}^n
 \ \lesssim_{n,j}\ \mathcal X_j(\delta)
 \ \lesssim_{n,j}\ \|\mathcal K_{2\delta}\|_{L^n(\R^n)\to L^n(S^{n-1})}^n .
\]
Consequently $\|\mathcal K_\delta\|_{L^n\to L^n}\lesssim_{\eps,n}\delta^{-\eps}$ for every $\eps>0$ is equivalent to $\mathcal X_j(\delta)\lesssim_{\eps,n,j}\delta^{-\eps}$ for every $\eps>0$.
\end{theorem}
\begin{proof}
Use chordal distance modulo sign. For separated directions the caps of radius $\delta/4$ are disjoint and have measure comparable to $v$. For every direction in such a cap the $2\delta$-tube with the same midpoint contains the original tube. Integrating over the caps gives
\[
 B(\T)\lesssim_n\|\mathcal K_{2\delta}\|^n.
\]
The upper bound on $\mathcal X_j(\delta)$ follows from \eqref{main}, using $B\ge1$.

Conversely, choose a maximal $\delta$-separated net. Every $\delta/3$-tube is contained in the $\delta$-tube with the same midpoint and nearest net direction, since the endpoints move by at most $\delta/2$. Thus on each net cell the supremum is bounded by a dimensional constant times the supremum for its net direction at radius $\delta$.

Each cell has measure $O_n(v)$. For each net direction choose a tube whose average approaches the supremum in that direction. Integrating and passing to the limit gives
\[
 \|\mathcal K_{\delta/3}\|^n\lesssim_n\sup_{\T} B(\T).
\]
The lower bound in \eqref{main} completes the proof.
\end{proof}

Theorem~\ref{K} concerns separated directions. Corollary~\ref{cor:criterion} uses the three-dimensional rectangular condition \eqref{eq:rect}, which permits repeated directions. Neither equivalence estimates the partition number on its own.

\begin{corollary}\label{shade}
Let $2^{1/q}<j<2$. Suppose each of $k$ classes in a partition satisfies $J\le j$ on the complete tubes. For all shadings of fractions $\theta_i=|Y_i|/v$ we have
\[
 \left|\bigcup_iY_i\right|\ge
 \frac{1}{k}\left(\frac{1-\kappa}{C}\right)^d v\sum_i\theta_i^n .
\]
\end{corollary}
\begin{proof}
Test $B(\T)$ on the indicator of the union and apply \eqref{main}.
\end{proof}

We now construct the partition directly for tubes whose intercepts depend polynomially on their slopes. Assume $d=n-1\ge2$, $q=1+1/d$ and $2^{1/q}<j<2$. Let $Q\subset\R^d$ be a fixed closed cube of positive side length, and let $P:Q\to\R^d$ be a polynomial map of degree at most $D\ge1$ with $\|P\|_{C^2(Q)}\le L_P$. For $\delta$-separated slopes $u_i\in Q$, let $T_i$ be the closed $\delta$-neighbourhood of the unit segment
\begin{equation}\label{eq:polyaxis}
 (P(u_i)+tu_i,t),\qquad |t|\le\ell(u_i),\qquad
 \ell(u)=\frac{1}{2\sqrt{1+|u|^2}}.
\end{equation}
Write $z_1(u),\ldots,z_d(u)$ for the roots of $p_u(t)=\det(DP(u)+tI_d)$ in $\mathbb C$, counted with multiplicity. Set
\[
 \Delta_P=\min_{u\in Q,\, |t|\le\ell(u)}\max_{1\le l\le d}|t-z_l(u)|.
\]
The minimum exists by continuity of the unordered multiset of roots.

\begin{theorem}[Polynomial families of tubes]\label{th:poly}
For the family in \eqref{eq:polyaxis} and every $0<\lambda\le1$,
\begin{equation}\label{eq:polyupper}
 \chi_j(\T,\lambda)\lesssim \lambda^{-d}\log^d(1+\lambda/\delta).
\end{equation}
If the slopes also form a $\delta$-net of $Q$, then
\begin{equation}\label{eq:polyexact}
 \chi_j(\T,1)\asymp
 \left[1+\log^+\!\left(\frac1{\Delta_P+\delta}\right)\right]^d,\qquad
 \log^+s=\max\{0,\log s\}.
\end{equation}
All implied constants depend only on $d,j,D,L_P,Q$. The order in \eqref{eq:polyupper} is attained for $P=0$ on such nets.
\end{theorem}

In three dimensions, for fixed $P$ and full nets, \eqref{eq:polyexact} gives a bounded partition number unless $p_u$ has a double root in $[-\ell(u),\ell(u)]$ for some $u\in Q$. In the latter case the order is $\log^2(2/\delta)$. For example, the lines for $P(u_1,u_2)=(u_2,0)$ have no common point, yet $p_u(t)=t^2$. For $P(u_1,u_2)=(0,c u_2)$ with $c\ne0$ fixed, the roots of $t(t+c)$ stay separated.

\begin{proof}
\emph{Construction of the weights.}
Let $B_i=B(u_i,\delta/4)\cap Q$. These sets are disjoint and $|B_i|\asymp_{d,Q}\delta^d$. On $T_i$ put
\[
 w_i(x,t)=\delta^d+\frac1{|B_i|}\int_{B_i}|p_u(t)|\dd u,\qquad F_t(u)=P(u)+tu ,
\]
and put $w_i=0$ elsewhere. We use the Jacobian and B\'ezout argument of Katz and Rogers \cite[Section~3]{KR} to bound their sum.

If $(x,t)\in T_i$, a point of the corresponding segment at height $t+O(\delta)$ lies within $\delta$ of $(x,t)$. Thus $F_t(B_i)\subseteq B(x,C\delta)$ by the uniform Lipschitz bound on $F_t$. Each regular preimage is isolated even over $\mathbb C$, so B\'ezout's theorem bounds the number of regular preimages of any value by $D^d$. The area formula gives
\[
 \sum_{i:(x,t)\in T_i}\int_{B_i}|p_u(t)|\dd u
 \le D^d |B(x,C\delta)|.
\]
Together with $N\delta^d\lesssim1$, this proves $\sum_iw_i\lesssim1$.

\emph{Distribution in height.}
Write $h_i=w_i^{-1/d}$ on $T_i$. The average of $p_u(t)$ over $B_i$ is a monic polynomial in $t$ of degree $d$. If $h_i>s$, its absolute value is below $s^{-d}$. Hence $t$ is within $1/s$ of one of its complex roots. The horizontal sections of $T_i$ have measure $O(\delta^d)$ and $v\asymp\delta^d$. This proves \eqref{eq:wtail} with $R_0=1/\delta$. Lemma~\ref{lem:localweights} gives \eqref{eq:polyupper} for $\lambda\ge\delta$. For $\lambda<\delta$ use singletons.

\emph{A refined bound for complete tubes.}
By Jensen's inequality,
\[
 h_i\le |B_i|^{-1}\int_{B_i}(\delta^d+|p_u(t)|)^{-1/d}\dd u.
\]
For each $u\in B_i$ the part of the time projection of $T_i$ outside $[-\ell(u),\ell(u)]$ has length $O(\delta)$, so its contribution to the time integral is $O(1)$. On this interval put $r(t)=\min_l|t-z_l(u)|$. Then
\[
 |p_u(t)|\ge r(t)^{d-1}\max\{\Delta_P,r(t)\},\qquad
 |\{t:r(t)<s\}|\le 2ds.
\]
On $r<\Delta_P$ the integral of $\Delta_P^{-1/d}r^{-1+1/d}$ is bounded by a convergent geometric sum over dyadic shells. On $r\ge\Delta_P$ the integrand is at most $\min(\delta^{-1},r^{-1})$. Dyadic summation now gives
\[
 \sup_i\E_i h_i\lesssim 1+\log^+(1/(\Delta_P+\delta)).
\]
Here we used the section bound and averaged over $B_i$. Lemma~\ref{lem:localweights} proves the upper half of \eqref{eq:polyexact}.

\emph{Lower bound on a full net.}
Take a minimizing pair $(u_0,t_0)$ for $\Delta_P$ and select the indices $I$ with $|u_i-u_0|\le r=\sqrt\delta$. For sufficiently small $\delta$ we have $M=\#I\asymp(r/\delta)^d$, since the $\delta$-balls about the selected slopes cover $B(u_0,r/2)\cap Q$. This also holds at the boundary of $Q$. Larger scales are covered by the trivial lower bound one.

Set $t=t_0-\operatorname{sgn}(t_0)s$ when $t_0\ne0$ and $t=s$ otherwise. For $Cr\le s\le c$, with $C$ large and $c>0$ small, all the selected segments meet height $t$, by the Lipschitz bound on $\ell$ and $\min_Q\ell>0$. Let $m_t$ count the horizontal radius-$\delta$ balls about their axes there. Their total measure is comparable to $r^d$. Taylor's formula places their union in a translate of
\[
 (DP(u_0)+tI_d)B(0,r)+B(0,C'\delta).
\]
The singular values $\sigma_l$ of the displayed matrix are uniformly bounded. Consequently
\[
 |\{m_t>0\}|\lesssim\prod_{l=1}^d(r\sigma_l+C'\delta)
 \lesssim r^d\big(|p_{u_0}(t)|+\delta/r\big)
 \le r^d\big((s+\Delta_P)^d+\sqrt\delta\big).
\]
H\"older on this union gives
\[
 \int_{\R^d}m_t^q\dd x\gtrsim
 \frac{r^d}{s+\Delta_P+\delta^{1/(2d)}} .
\]
Integrate in $s$ and use the trivial lower bound $Mv$ for the full moment. Since $\Delta_P+\delta^{1/(2d)}\le 2(\Delta_P+\delta)^{1/(2d)}$ when $\Delta_P+\delta\le1$, we obtain
\[
 \int\Big(\sum_{i\in I}\one_{T_i}\Big)^q
 \gtrsim Mv\big[1+\log^+(1/(\Delta_P+\delta))\big].
\]
A partition into $K$ admissible classes restricts to $I$. By the lower bound in \eqref{main}, $A\lesssim_{d,j} K^{1/d}$ for the selected family. Testing \eqref{norm} on the all-ones vector gives the upper bound $O(K^{1/d}Mv)$ for this moment, proving \eqref{eq:polyexact}.

\emph{Sharpness for retained sets.}
For $P=0$ on a full net, choose $Y_i$ of measure $\lambda v$ containing the horizontal radius-$\delta$ balls about the axes for $0\le t\le c_Q\lambda$, with $c_Q>0$ small. At each such height their total measure is comparable to one and their union has measure $O((\delta+t)^d)$. Thus
\[
 \int\Big(\sum_i\one_{Y_i}\Big)^q\gtrsim\log(1+\lambda/\delta).
\]
As above, \eqref{main} applied to the retained sets bounds this by $O(K^{1/d}N\lambda v)=O(K^{1/d}\lambda)$. This proves the matching lower bound in \eqref{eq:polyupper}.
\end{proof}

Even when the partition number in \eqref{eq:polyexact} grows logarithmically, these weights give $|\bigcup_iY_i|\gtrsim v\sum_i\theta_i^{d+1}$ without logarithmic loss, since \eqref{eq:wtail} gives $w_i\ge(\theta_i/(2C_0))^d$ on at least half of each $Y_i$ and $\sum_iw_i\lesssim1$.

We now compare the full James condition with the tests in \eqref{restricted}. We impose those tests on \emph{every subfamily}, so both index sets in a test may be chosen freely, provided they are disjoint and nonempty. Let $\F=(F_i)_{i=1}^N$ consist of sets of common measure $0<v<\infty$. Keep $d\ge2$, $p=d+1$, $q=p/d$ and $2^{1/q}<j<2$. In the normalized coordinates of \eqref{eq:coefficient}, write
\[
 \mathcal N(x)=v^{-1/q}N_q(x),\qquad
 u_I=\frac{\one_I}{\mathcal N(\one_I)},\qquad
 J_{\rm ind}(\F)=
 \max_{\substack{I,K\ne\varnothing\\ I\cap K=\varnothing}}
       \mathcal N(u_I+u_K).
\]
Use zero for the empty maximum. Since the two signs yield the same norm, $J_{\rm ind}(\F)\le J(X_q(\F))$. Let $\chi_j^{\rm ind}(\F)$ be the least number of classes with $J_{\rm ind}\le j$. To compare the resulting volume estimates define, as in \eqref{eq:indicator},
\[
 V_p(\F)=\sup_{\substack{Y_i\subseteq F_i\\ |\cup_iY_i|>0}}
   \frac{v\sum_i(|Y_i|/v)^p}{|\bigcup_iY_i|}.
\]

\begin{theorem}[Full James bounds and indicator tests]\label{th:hereditary}
If $J(X_q(\F))\le j$, then $V_p(\F)\lesssim_{d,j}1$. Over all equal-measure families of $N$ sets,
\begin{equation}\label{eq:hereditary}
 \sup_{\substack{\#\F=N\\ J_{\rm ind}(\F)\le j}}V_p(\F)
 \asymp_{d,j}\log(2N),\qquad
 \sup_{\#\F=N}\frac{\chi_j(\F,1)}{\chi_j^{\rm ind}(\F)}
 \asymp_{d,j}\log(2N).
\end{equation}
The same sequence of families attains both orders with $J_{\rm ind}(\F)\le j$ and $J(X_q(\F))\to2$.
\end{theorem}
\begin{proof}
\emph{Upper bounds.}
Use the normalized generators $f_i=v^{-1/q}\one_{F_i}$ in \eqref{norm}. Testing the averaging inequality on $\one_{\cup_iY_i}$ and applying Theorem~\ref{th:list} give
\begin{equation}\label{eq:testcomparison}
 V_p(\F)\le B=A^d\asymp_{d,j}\chi_j(\F,1).
\end{equation}
This proves the assertion under the full James bound.

Suppose $J_{\rm ind}(\F)\le j$. For every nonempty $I$ put $m_I=\sum_{i\in I}\one_{F_i}$. The proof of Lemma~\ref{lem:binomial} uses only the complementary tests within $I$, so $\int D_j(m_I)\le0$. Since $D_j(k)/k^q\to1-(j/2)^q>0$, we have $D_j(k)\ge c k^q-C k$ for all integers $k\ge0$, with $c,C>0$ depending on $d,j$. Hence
\[
 \mathcal N(\one_I)^q=\frac1v\int m_I^q\lesssim_{d,j}|I|.
\]
After taking absolute values and relabelling, assume $x_1\ge\cdots\ge x_N\ge x_{N+1}=0$. Decomposing $x$ into indicators of initial intervals gives
\[
 \mathcal N(x)\lesssim_{d,j}\sum_{k=1}^N (x_k-x_{k+1})k^{1/q}
 \lesssim_d\sum_{k=1}^N x_k k^{-1/p}
 \le\|x\|_{\ell_q}\Big(\sum_{k=1}^N k^{-1}\Big)^{1/p}.
\]
It follows that $A^d\lesssim_{d,j}\log(2N)$. By \eqref{eq:testcomparison} this proves the upper bound for $V_p$. Applying the same estimate within each class of a minimizing indicator partition gives the upper bound for the ratio.

\emph{A family attaining both orders.}
Take independent events $E_i$ of probabilities $p_i=c i^{-1/p}$ on a common probability space. Outside this space adjoin pairwise disjoint sets $P_i$ of measure $1-p_i$, and put $F_i=E_i\cup P_i$. Thus $v=1$. For $x_i\ge0$ put $S=\sum_i x_i\one_{E_i}$ and $M=\sum_i p_i x_i$. Then
\begin{equation}\label{eq:bernmodel}
 M^q\le\mathcal N(x)^q\le\sum_i x_i^q+M^q .
\end{equation}
Jensen gives the lower bound. For the upper bound write $S_{-i}=S-x_i\one_{E_i}$. Independence, subadditivity and concavity of $t^{q-1}$ give
\[
 \E S^q=\sum_i p_i x_i\E(x_i+S_{-i})^{q-1}
 \le\sum_i p_i x_i^q+M^q .
\]
The sets $P_i$ contribute $\sum_i(1-p_i)x_i^q$.

For $|I|=k$, $\sum_{i\in I}p_i\le qc k^{1/q}$ and $\mathcal N(\one_I)\ge k^{1/q}$. Consequently \eqref{eq:bernmodel} gives
$\mathcal N(u_I+u_K)^q\le 2+(2qc)^q$ for disjoint $I,K$. Fix $0<c<1$ so small that $2+(2qc)^q\le j^q$. For example, $c=1/5$ works at $q=3/2$ and $j=j_*$. With $Y_i=E_i$ we have
\[
 \left|\bigcup_iY_i\right|\le1,\qquad
 \sum_i |F_i|\theta_i^p=c^p\sum_{i=1}^N\frac1i .
\]
As $\chi_j^{\rm ind}(\F)=1$, both lower bounds follow from \eqref{eq:testcomparison}.

Finally, take two vectors supported on the odd and even indices, respectively, with entries $p_i^{p-1}$ on their supports. For each vector $M=\sum_{i\in{\rm supp}\,x}p_i^p\to\infty$ and $\mathcal N(x)^q\le M+M^q$. Thus after normalization both means tend to one. By disjoint coordinate supports and \eqref{eq:bernmodel}, the two signed norms tend to two.
\end{proof}

Here the retained fractions vary with $i$. The exact bound for a common retained fraction in Theorem~\ref{th:exact} remains valid under \eqref{restricted}. The examples above can be realized inside a common ball of centred tubes by the rescaling following \eqref{restricted}. In this realization the $F_i$ are themselves shadings. For complete tubes the next example gives a strict separation at the threshold $j_*$.

\begin{proposition}[Three complete tubes]\label{prop:three}
For every sufficiently small $\delta$ there are three complete tubes in the unit ball of $\R^3$ with $\delta$-separated directions satisfying \eqref{eq:rect} with $H=100$, for which
\[
 J_{\rm ind}(\T)< j_*<J(X_\T),\qquad
 \chi_{j_*}^{\rm ind}(\T)=1,\qquad \chi_{j_*}(\T,1)=2.
\]
\end{proposition}
\begin{proof}
Let $q=3/2$ and $a=6/5$. Take unit segments on the lines
\[
 (a\delta t,-b,t),\qquad (0,0,t),\qquad (-a\delta t,e,t)
\]
with midpoints at $t=0$, numbered in the displayed order. For $0<b,e<2\delta$ their tubes lie in the unit ball. The smallest directional chord divided by $\delta$ tends to $a>1$. A prism containing even one tube has both widths at least $2\delta$, so \eqref{eq:rect} holds.

At $b=0$ the overlap fraction of tubes $1,2$ is at least
\[
 \frac{\int_{-0.49}^{0.49}(1-0.6|t|)^2\dd t}{1+4\delta/3}>0.70
\]
for small $\delta$, by inscribing a disk in the intersection of the two horizontal disks of radius $\delta$. At $b=2\delta$ the fraction is zero. By continuity choose $b$ giving fraction $\rho=(1+\sqrt2)/4$. Choose $e<2\delta$ so close to $2\delta$ that $b+e>2\delta$ and the overlap fraction $\beta$ of tubes $2,3$ is positive and arbitrarily small. The outer tubes are disjoint.

Put $g(s,t)=(s+t)^q-s^q-t^q$. The normalized norm satisfies
\[
 \mathcal N(x)^q=\sum_i|x_i|^q+\rho g(|x_1|,|x_2|)+\beta g(|x_2|,|x_3|).
\]
The largest two-coordinate test has excess over $2$ in the $q$th power equal to $\rho g(1,1)=1/2$. At $\beta=0$, each of the three singleton-versus-pair tests has excess at most $\rho g(1,2^{-1/q})<1/2$. They remain strictly below the threshold for sufficiently small $\beta>0$.

Now $e_2$ and $w_s=(1-s^q)^{1/q}e_1+s e_3$ are unit vectors. The first interaction changes by $O(s^q)$ and $g(1,s)=qs+o(s)$, so
\[
 \mathcal N(e_2\pm w_s)^q=5/2+q\beta s+o(s)>5/2
\]
for small $s>0$. Fix such an $s$ and increase $b$ slightly. This strictly decreases $\rho$ while preserving the last strict inequality. Indeed, on lines parallel to the displacement the two sections are intervals whose overlap is nonincreasing in $b$. On the line through the two midpoints their half-lengths are both $\delta$, so the decrease is strict on a positive-measure set of nearby lines. All indicator tests now pass strictly. The two outer tubes can share a class, giving the claimed partition numbers.
\end{proof}

The distinction in Proposition~\ref{prop:three} already occurs for complete tubes. The logarithmic lower bound in \eqref{eq:hereditary} has only been established here for general sets and for shadings. Moreover, for $N\lesssim\delta^{-2}$ the factor $\log(2N)$ can be absorbed into an arbitrarily small power loss in $\delta$.

\end{revision}

\begin{revision}
\section{A strict volume gain for complete tubes}\label{sec:gap}

We return to the three-dimensional setting of Section~\ref{sec:start}. All tubes are complete. We write
\[
 m=\sum_i\one_{T_i},\qquad V=\{m>0\},\qquad
 S=\int m=Nv,\qquad u=|V|/S.
\]
Recall that $q=3/2$, $j_*=(5/2)^{2/3}$ and $c_*$ is the sharp measurable-set constant in \eqref{eq:threshold}.

\begin{theorem}\label{gap}
There are absolute constants $\sigma>0$ and $\gamma>0$ such that for every finite nonempty family of complete round $\delta$-tubes of unit axial length contained in the unit ball of $\R^3$, $0<\delta<1/100$,
\begin{equation}\label{vgap}
 J(X_{\T})\le j_*+\sigma
 \quad\Longrightarrow\quad
 \left|\bigcup_i T_i\right|\ge(c_*+\gamma)\sum_i|T_i|.
\end{equation}
No separation of directions or rectangular counting condition is imposed.
\end{theorem}

Thus, at $j_*$, complete tubes have a strictly larger optimal volume fraction than general measurable sets. The proof establishes the existence of $\gamma$ but not its optimal value.

If $k$ classes meet the hypothesis, summing their union measures gives $|V|\ge(c_*+\gamma)S/k$. Since the hypothesis passes to subfamilies, it follows that $\chi_{j_*+\sigma}(\T,1)\ge(c_*+\gamma)R$ for $j_*+\sigma<2$. Also, removing sets of total measure at most $\gamma S/2$ in a single class leaves a union of measure at least $(c_*+\gamma/2)S$. These assertions concern tubes that are complete before removal.

We first use the James condition to constrain any sequence approaching the sharp measurable-set bound. We then pass to a family of infinite cylinders and examine its planar sections.

\begin{proof}[First part of the proof of Theorem~\ref{gap}]
\emph{Near equality.}
If the assertion fails, there is a sequence of families for which
\[
 J\le j'=j_*+o(1),\qquad j'\ge j_*,\qquad u\le c_*+o(1).
\]
Fix $j_*<j''<2$. Since $D_{j''}(k)/k^q\to1-(j''/2)^q>0$, eventually
\[
 D_{j'}(k)\ge D_{j''}(k)\ge c_1 k^q-c_2 k\qquad(k\ge1)
\]
for fixed $c_1,c_2>0$. By \eqref{neg}, $\int m^q=O(S)$.

Set $D=D_{j_*}$. Since $\E K_m^q\le m^q$, we have
\[
 \int(D(m)-D_{j'}(m))=o(S).
\]
Now use $aS-h|V|\ge-o(S)$ in \eqref{line}, together with \eqref{neg}, to obtain
\begin{equation}\label{near}
 \begin{gathered}
 u\longrightarrow c_*,\qquad \int D(m)=o(S),\qquad
 \int_{\mathcal D}m^q=o(S),\\
 \mathcal D=\{m>0,\ m\notin\{3,4\}\}.
 \end{gathered}
\end{equation}
The empty-group term forces $N\to\infty$ since $\int m^q\ge S$. Moreover, $Nv=|V|/u$ is bounded, so $\delta\to0$. Write $\mathcal G=\{m=3\text{ or }4\}$.

\emph{Random splits with paired indices.}
Fix a matching $\mathcal M$, i.e., a collection of pairs of indices with no repeated index. Assign the two members of each pair to opposite groups by a fair coin and each unpaired index by its own coin. All coins are independent.

Let $s,t$ denote the two group multiplicities, and set
\[
 A_+=\int s^q,\qquad A_-=\int t^q.
\]
On $\mathcal G$, flipping one coin changes either restricted integral by at most $2\cdot4^qv$. Revealing the coins one at a time and summing the variances of the martingale differences bounds each variance by $O(Nv^2)$. The two groups are symmetric. Together with \eqref{near}, this yields
\[
 \E|A_+-A_-|=O(\sqrt N\,v)+o(S)=o(S).
\]
For each assignment, divide the two complementary index indicators by their own norms in \eqref{eq:generalnorm}. By \eqref{restricted} their normalized sum has norm at most $j'$. Multiplication by the larger norm and coordinatewise monotonicity give
\[
 \int m^q\le(j')^q\max(A_+,A_-).
\]
This is immediate if a group is empty. Taking expectations then gives
\[
 \int m^q\le(j')^q\E A_++o(S).
\]

At any point shared by the two members of a matched pair, their contribution to $s$ is one, rather than the sum of two independent fair bits. Convexity implies that each such replacement decreases the expected $q$th power. On $\mathcal G$ the decrease per pair is at least
\[
 \zeta=\frac14\min_{l=0,1,2}
 \big((l+2)^q-2(l+1)^q+l^q\big)>0.
\]
Indeed, condition on the sum $l$ of the remaining contributions, using independence between distinct matching blocks. Thus
\[
 \E A_+\le\int\E K_m^q-\zeta
 \sum_{\{i,k\}\in\mathcal M}|T_i\cap T_k\cap\mathcal G|.
\]
Since $\int D_{j'}(m)=o(S)$, comparison with the preceding lower bound on $\E A_+$ shows that the sum is $o(S)$. On $\mathcal D$ the sum of matched incidence counts is at most $m/2$. Consequently, uniformly in the matching,
\begin{equation}\label{matching}
 \sum_{\{i,k\}\in\mathcal M}|T_i\cap T_k|=o(S).
\end{equation}

\emph{Isolation of most tubes.}
For every fixed $\alpha>0$, all but $o(N)$ indices satisfy
\begin{equation}\label{isolated}
 |T_i\cap T_k|<\alpha v\qquad(k\ne i).
\end{equation}
To prove this, choose a maximal matching among pairs with overlap at least $\alpha v$. Its endpoints number $o(N)$ by \eqref{matching}. Every remaining vertex with a neighbour is adjacent to an endpoint.

Discard also the $o(N)$ indices with $|T_i\cap\mathcal D|\ge\alpha v/2$. Each endpoint has at most $8/\alpha$ neighbours that have not been discarded: their respective overlaps on $\mathcal G$ each have measure at least $\alpha v/2$, and $m\le4$ there. This proves \eqref{isolated}.
\end{proof}

The matching argument is where the James condition supplies information beyond the multiplicity distribution. The next lemma prevents coincidence of axes after rescaling, even when some angles tend to zero.

\begin{lemma}\label{close}
Write the axis segment of $T_i$ as $S_i=\{x_i(t)=c_i+t e_i:t\in I\}$, where $I=[-1/2,1/2]$ and $|e_i|=1$. For fixed $0<\ell<1/4$ and $0<\eta<1/10$ put
\[
 E_i=\{t\in I:\dist(t,\partial I)\ge\ell,\
             \min_{k\ne i}\dist(x_i(t),S_k)\le\eta\delta\}.
\]
Along the sequence in \eqref{near}, $N^{-1}\sum_i |E_i|\le 240\eta+o(1)$.
\end{lemma}
\begin{proof}
Let $B_i$ consist of the parameters for which at least four other segments lie within $\delta/2$ of $x_i(t)$. At such a parameter the normal disk of radius $\delta/2$ lies in $T_i\cap\{m\ge5\}$. Hence \eqref{near} implies $\sum_i|B_i|=o(N)$.

Let $H_i$ be the set of points contained in an interval in $I$ where $B_i$ has density at least $1/2$. The weak $(1,1)$ inequality for the uncentred interval maximal operator gives
\[
 \sum_i|H_i|=o(N).
\]
Ignore the $o(N)$ indices failing \eqref{isolated} for $\alpha=\ell/20$.

For each remaining $i$, consider an index $k$ witnessing a parameter $t\in E_i\setminus H_i$. Set $\theta=|e_i\times e_k|$ and
\[
 d_k=\min\{\ell/2,\ \delta/(20\theta)\},
\]
where the second entry is infinity if $\theta=0$. There is a one-sided interval $I_k\subset I$, starting at $t$, of length $d_k$ on which $\dist(x_i(\cdot),S_k)\le\delta/2$. Indeed, move from a nearest point of $S_k$ in a direction having at least $1/2$ of length available, and move along $S_i$ in the better aligned direction. The unit velocities differ by at most $\sqrt2\,\theta$, giving the distance bound
\[
 \eta\delta+\sqrt2\,\theta d_k<\delta/2.
\]
The normal disks of radius $\delta/2$ swept along $I_k$ give
\[
 |T_i\cap T_k|\ge\pi\delta^2 d_k/4\ge vd_k/5.
\]
In view of \eqref{isolated}, $d_k<\ell/2$. Projecting the line of $S_i$ orthogonally to $e_k^\perp$ therefore shows that the full set of parameters witnessed by $k$ has length at most $2\eta\delta/\theta=40\eta d_k$.

At least half of $I_k$ lies outside $B_i$, since the chosen starting point $t$ does not belong to $H_i$. Outside $B_i$, the intervals $I_k$ have multiplicity at most three. Hence
\[
 \sum_k d_k\le6,\qquad |E_i\setminus H_i|\le240\eta.
\]
Averaging over $i$ proves the claim.
\end{proof}

\begin{lemma}\label{limit}
For every $R>1$ and $a_0>1/c_*$ the assumed sequence gives a nonempty, locally finite family of distinct infinite circular cylinders of radius one in $\R^3$ whose multiplicity $M$ satisfies
\begin{equation}\label{local}
 M\in\{0,3,4\}\ \text{a.e.},\qquad
 |B(0,R)|^{-1}\int_{B(0,R)} M\le a_0.
\end{equation}
\end{lemma}
\begin{proof}
\emph{Choice of centres.}
Choose $x$ uniformly in $V$ and put $m_x(y)=m(x+\delta y)$. Fubini gives
\[
 \begin{aligned}
 \E_x\frac{1}{|B(0,R)|}\int_{B(0,R)}m_x&\le S/|V|\longrightarrow1/c_*,\\
 \E_x\int_{B(0,L)}m_x^q\one_{\mathcal D}(x+\delta y)\dd y
 &\le\frac{|B(0,L)|}{|V|}\int_{\mathcal D}m^q=o(1)
 \end{aligned}
\]
for each fixed $L$. By Markov's inequality the event that the mean over $B(0,R)$ is at most $a_0$ has probability bounded below by a positive constant.

For each $S_i$ meeting $B(x,L\delta)$, let $t_i(x)=(x-c_i)\cdot e_i$. Exclude $x$ if this parameter lies outside $[-1/2+\ell,1/2-\ell]$ or belongs to $E_i$ in Lemma~\ref{close}. The excluded probability is at most
\[
 \frac{\pi L^2\delta^2}{|V|}
 \sum_i (2\ell+2L\delta+|E_i|)
 \lesssim L^2(\ell+\eta+L\delta+o(1)).
\]
Here we integrate the actual projection parameter of $x$ along each axis, not a thickening of $E_i$.

For each integer $L\ge1$, choose fixed positive $\ell_L,\eta_L$ sufficiently small that the sum of the limiting upper bounds for these probabilities is less than half the positive probability of the mean bound. At step $s$, impose the exclusions for $1\le L\le s$ and require the bad integral over $B(0,s)$ to be at most $1/s$. For fixed $s$, these conditions and the mean bound hold at some centre sufficiently far along the sequence. Choose such centres successively with $\delta\downarrow0$.

\emph{Local compactness.}
In the rescaled coordinates, the number of tubes meeting any fixed ball $B(0,L)$ is uniformly bounded. Indeed, each contributes a full unit ball inside $B(0,L+2)$, while
\[
 \int_{B(0,L+2)}m_x\le4|B(0,L+2)|+o(1).
\]
For any rescaled segment meeting $B(0,L)$, the projection of the origin onto its axis lies on the segment, at distance at least $\ell_L/\delta$ from both endpoints. Thus each such segment extends to infinity in both directions in the limit.

Represent a supporting line by its unoriented direction and closest point to the origin. Sort by distance of the segment to the origin and pass to a diagonal subsequence, discarding entries tending to infinity. This gives a locally finite list of limiting lines. At least one survives since $x\in V$.

\emph{Distinctness and multiplicity.}
No two limiting lines coincide. Otherwise choose $L$ larger than their distances to the origin plus two. The closest point on the first rescaled line would have distance tending to zero from the second segment, whose endpoints escape to infinity. This contradicts the exclusion of $t_i(x)\in E_i$ for the fixed $\eta_L$.

The cylinders are therefore distinct. Their indicators converge locally almost everywhere away from the limiting sides. By the uniform local count bound and dominated convergence, both the vanishing bad integrals and the mean bound pass to the limit, giving \eqref{local}.
\end{proof}

\begin{lemma}\label{parallel}
A nonempty, locally finite family of distinct infinite unit circular cylinders in $\R^3$ whose multiplicity lies in $\{0,3,4\}$ almost everywhere has parallel axes and covers space almost everywhere.
\end{lemma}
\begin{proof}
\emph{Full coverage.}
A generic broken line between two points off the sides crosses only one side at a time, transversely. In fact, only finitely many cylinders intervene in a bounded ball. Two distinct sides intersect in a set of dimension at most one, possibly with isolated tangencies; this follows from normal sections for parallel axes and from the two quadratic equations below for nonparallel axes. The cones over these intersections from either endpoint, as well as the tangent directions, exclude only a null set of intermediate points.

Membership is locally constant off the sides, and each crossing changes the count by one. A path starting at a covered point cannot reach a point of count zero. Hence the count is three or four off the sides.

\emph{Exclusion of nonparallel intersections.}
Suppose two nonparallel cylinders have overlapping interiors. Their axes have distance $0\le a<2$. Choose the coordinate $x$ along their common normal, and choose $y,z$ as signed transverse displacements in the plane perpendicular to the normal, one perpendicular to each respective axis. This is an invertible, possibly nonorthogonal coordinate system. The surfaces have equations
\[
 P=x^2+y^2-1=0,\qquad R=(x-a)^2+z^2-1=0.
\]
There are transverse intersection arcs with $y,z\ne0$. At a point of such an arc lying on no other side, the four sectors would include two with counts differing by two. This is impossible. By local finiteness and analyticity, on a compact subarc a third cylinder side must contain a nontrivial open subarc.

First let $0<a<2$. Reduce the third quadratic modulo $P,R$ to the form
\[
 p_2(x)+p_1(x)y+\widetilde p_1(x)z+e yz,
\]
where the subscripts indicate degree bounds and $e$ is constant. Along the arc,
\[
 y^2=1-x^2,\qquad z^2=1-(x-a)^2.
\]
The two polynomials and their product are nonsquares in $\R(x)$, as their simple zeros are disjoint. The elements $1,y,z,yz$ are thus linearly independent over $\R(x)$. Indeed, $(u+vy)^2$ can be rational only if $uv=0$, so $z$ cannot lie in the first quadratic extension. The same argument applies to germs on the arc. Therefore the third equation is $\alpha P+\beta R=0$ for constants $\alpha,\beta$.

In orthonormal coordinates the quadratic part of the squared-distance equation of a cylinder is $I-ee^{\top}$, with $e$ its unit axis direction. Taking traces gives $\alpha+\beta=1$. It follows that
\[
 e_3e_3^{\top}=\alpha e_1e_1^{\top}+\beta e_2e_2^{\top}.
\]
The right-hand side has rank two unless $\alpha\beta=0$, which would duplicate a cylinder.

Now let $a=0$. The axes intersect at the origin. The arcs lie on ellipses in the planes $y=\pm z$. By analyticity, the third cylinder side contains a whole such ellipse. A plane section containing the ellipse is transverse to the axis, and the centre of the ellipse is the intersection of the axis and the plane. Thus the third axis passes through the origin.

On the section plane the quadratic form is $I_{\rm plane}-vv^{\top}$, where $v$ is the orthogonal projection of the unit axis direction. The ellipse determines this form and hence $v$ up to sign. This leaves at most two unoriented axes, already accounted for by the original two cylinders. Again, this is impossible.

\emph{A common direction.}
We have proved that cylinders with overlapping interiors have parallel axes. Along the generic path used above, consecutive regions share at least three cylinders. Their common axial direction therefore stays fixed. This proves the assertion for the entire family.
\end{proof}

\begin{lemma}\label{disk}
For a locally finite family of distinct unit disks in $\R^2$ with multiplicity $m_0\in\{3,4\}$ almost everywhere,
\begin{equation}\label{density}
 \int_{B(0,t)}m_0\ge D_0\,\pi t^2-O(1+t),\qquad
 D_0=\frac{3\pi}{7\sin(\pi/7)}.
\end{equation}
The implied constant is absolute.
\end{lemma}
\begin{proof}
\emph{Counting fourfold regions.}
For $t\ge4$ take all $N_t$ disks with centres in $B(0,t)$. Only $O(t)$ centres lie in the annulus of radii $t-2,t+2$: integrate the upper multiplicity bound over this annulus enlarged by one. Consequently
\[
 \int_{B(0,t)}m_0=\pi N_t+O(t).
\]
Consider all positive-area intersections of four selected disks. Their interiors are disjoint, since no open set has multiplicity five. There are at most $7N_t$ such intersections by the order-four planar Voronoi bound of Lee \cite{Lee}.

Indeed, choose a point inside each intersection and off every circle. The four corresponding centres are strictly closer to the point than any other selected centre. A small generic perturbation preserves all these finitely many strict comparisons, so degeneracies do not affect the bound. Each quadruple gives a distinct full-dimensional cell. The count is immediate for fewer than five sites.

\emph{Perimeter and area.}
Every circle whose centre has norm less than $t-2$, except at finitely many intersection points, borders a fourfold region inside and a threefold region outside. All disks involved are selected. If $P_\nu$ are the perimeters of the full fourfold intersections, then
\[
 \sum_\nu P_\nu\ge2\pi N_t-O(t),\qquad P_\nu\le2\pi.
\]
The upper bound follows from convexity. At each boundary point of an intersection at least one defining unit disk supports the entire intersection. The planar reverse isoperimetric inequality of Borisenko and Drach \cite{BD} therefore gives, for its area $A_\nu$,
\[
 A_\nu\ge g(P_\nu),\qquad g(s)=s/2-\sin(s/2),\quad 0\le s\le2\pi.
\]
This form also applies to circular polygons with corners. Pad the perimeters with zeros to make a list of length $7N_t$. Since $g$ is increasing, convex and $1$-Lipschitz, Jensen's inequality yields
\[
 \begin{aligned}
 \sum_\nu A_\nu&\ge7N_tg(2\pi/7)-O(t)\\
 &=(\pi-7\sin(\pi/7))N_t-O(t).
 \end{aligned}
\]
All these regions lie in $B(0,t+1)$. Hence their total area is at most the area covered four times in that disk:
\[
 \int_{B(0,t+1)}(m_0-3)=\pi N_t-3\pi t^2+O(t).
\]
Combining the two estimates gives \eqref{density}. The same bound holds for smaller $t$ after adjusting the error.
\end{proof}

\begin{proof}[Completion of the proof of Theorem~\ref{gap}]
We have the strict numerical comparison
\[
 1/c_*=3.0692461\ldots
 <D_0=3.1031281\ldots .
\]
For example, the binomial sums give $1/c_*<3.070$, while the alternating Taylor bound on $\sin(\pi/7)$ gives $D_0>3.10$. Choose $1/c_*<a_0<D_0$.

For a fixed large $R$, apply Lemmas~\ref{limit} and~\ref{parallel}. Sections perpendicular to the common axial direction are unit disks, with covering multiplicity three or four almost everywhere. At axial coordinate $s$, the ball has sectional radius $\sqrt{R^2-s^2}$. Integrating \eqref{density} over $-R\le s\le R$ yields
\[
 \int_{B(0,R)} M\ge D_0|B(0,R)|-O(R^2).
\]
The error is uniform over the limiting configurations. For sufficiently large $R$ this contradicts \eqref{local}, proving the existence of $\sigma,\gamma$.
\end{proof}

\begin{corollary}\label{higher}
Let $n\ge3$, $q=n/(n-1)$, $c=2^{q-1}$ and $\widehat j_n=(4c/(1+c))^{1/q}$. For finite families of measurable sets with $J(X_q(\F))\le\widehat j_n$ the infimum of $u(\F)$ is $1/2$. For complete round $\delta$-tubes in the unit ball of $\R^n$, $0<\delta<1/100$, there exist $\sigma_n,\gamma_n>0$ such that
\[
 J(X_{\T})\le\widehat j_n+\sigma_n\quad\Longrightarrow\quad
 u\ge\tfrac12+\gamma_n .
\]
\end{corollary}
\begin{proof}
\emph{Measurable sets.}
Lemma~\ref{lem:binomial} holds for every $1<q\le2$ and threshold $j'\in(2^{1/q},2)$. By \eqref{sigbounds}, for $k\ge1$,
\[
 \begin{aligned}
 k^q-\widehat j_n^q\E K_k^q
 &\ge\frac{c-1}{1+c}(k-2)k^{q-1}\\
 &\ge\frac{c(c-1)}{1+c}(k-2).
 \end{aligned}
\]
The second inequality is strict for $k\ne2$, with a gap at least a positive multiple of $k^q$ depending on $n$. Integration over the union and \eqref{neg} give $u\ge1/2$.

For sharpness, take $N$ sets on the uniform space of ordered pairs from $\{1,\dots,N\}$. Set $i$ contains every pair in which $i$ occurs. Adjoin one private atom of mass $(2^q-1)/N^2$ to each set, correcting the diagonal. The unnormalized norm satisfies
\[
 N_q(x)^q=\E(|x_I|+|x_{I'}|)^q
\]
for independent uniform indices $I,I'$, and
\[
 u=\frac{1+(2^q-1)/N}{2+(2^q-2)/N}\longrightarrow\frac12.
\]
For disjoint nonnegative vectors $a,b$, put $Z=a_I+b_I$ and $\phi_Y(t)=\E e^{-tY}$. Since $\phi_{a_I}+\phi_{b_I}=1+\phi_Z$, we have
\[
 \phi_{a_I}^2+\phi_{b_I}^2\ge(1+\phi_Z)^2/2.
\]
Use the integral representation
\[
 x^q=C_q\int_0^\infty(e^{-tx}-1+tx)t^{-q-1}\dd t,
\]
which follows by scaling with $C_q>0$ when $1<q<2$. The constant and linear terms cancel, giving
\[
 \begin{aligned}
 N_q(a)^q+N_q(b)^q
 &\ge\tfrac12 N_q(a+b)^q+\E Z^q\\
 &\ge(\tfrac12+2^{-q})N_q(a+b)^q.
 \end{aligned}
\]
Lemma~\ref{cut} now gives $J\le\widehat j_n$.

\emph{Strict gain for tubes.}
If the tube assertion fails, take a sequence with $J\le\widehat j_n+o(1)$ and $u\le1/2+o(1)$. Applying \eqref{neg} and the supporting line above as in \eqref{near}, with $D=D_{\widehat j_n}$, yields
\[
 u\to1/2,\qquad \int D(m)=o(S),\qquad
 \int_{\{m\ne2\}}m^q=o(S).
\]
Again $N\to\infty$ and $\delta\to0$.

The matching argument through \eqref{isolated} applies with upper count two in place of four and $\zeta=(2^q-2)/4$. In Lemma~\ref{close}, take two other nearby segments in the definition of $B_i$, use $\theta=\sqrt{1-(e_i\cdot e_k)^2}$, and replace normal disks by normal $(n-1)$-balls. Their swept volume over $I_k$ is at least $c_nvd_k$ for some $c_n>0$, so take $\alpha=c_n\ell/4$. Outside $B_i$ the intervals have multiplicity at most one.

The exclusion bound in Lemma~\ref{limit} has $O_n(L^{n-1})$ in place of $O(L^2)$. Consequently we obtain a nonempty locally finite family of distinct infinite unit cylinders with multiplicity zero or two almost everywhere.

Since $n\ge3$, each side is a connected real analytic hypersurface. Two distinct sides cannot share an open patch: otherwise the second squared-distance equation vanishes on the entire first side by analyticity. Its lines force parallel axes, and the transverse unit spheres then coincide. Local finiteness therefore gives a patch of one side disjoint from every other side. The count jumps by one there, a contradiction.
\end{proof}

For both Theorem~\ref{gap} and Corollary~\ref{higher}, it suffices to impose \eqref{restricted} at the stated threshold and exponent. Indeed, Lemma~\ref{lem:binomial} and the matching argument use only these tests; all subsequent steps depend on the geometry of the complete tubes. This is what supplies the strict gain in volume fraction. The argument gives no improvement in the exponent of $\delta$ in the rectangular problem.
\end{revision}

\section{Further results}\label{sec:other}

We compare the James constant and the cubic averaging constant for families of complete tubes in $\R^3$ with the same directions. Recall that
\[
 \|x\|_{X_\T}^q=\frac1v\int\left(\sum_i|x_i|\one_{T_i}\right)^q,\qquad q=3/2 .
\]

\begin{theorem}[Complete tubes with the same James constant]\label{th:example}
For every sufficiently small $\delta$ there are two families $\T_0,\T_1$ of distinct tubes satisfying \eqref{eq:rect} with $H=100$, with identical lists of directions and
\[
 R(\T_0)=R(\T_1)=\frac{2}{1+\delta^2},\qquad
 J(X_{\T_0})=J(X_{\T_1}),\qquad
 B(\T_0)\le2,\quad B(\T_1)\asymp L^2 .
\]
\end{theorem}
\begin{proof}
\emph{Construction.} Use coordinates $(x,t)\in\R^2\times\R$. With $M=\lfloor10^{-4}/\delta\rfloor$, let $u$ run over the grid $50\delta\{0,\ldots,M-1\}^2$ of Corollary~\ref{cor:criterion}. There are $N=M^2\asymp\delta^{-2}$ slopes. Take the unit segments with midpoints at $t=0$ on the lines
\[
 x=(1+t)u\quad\text{in the first family},\qquad x=tu\quad\text{in the second}.
\]
At height $t$, each tube section lies within $2\delta$ of the indicated point, and $|t|\le1/2+\delta$. The first family is therefore disjoint.

In the second family the sections are disjoint for $|t|\ge1/10$. The portion of a tube with axial coordinate of modulus between $.11$ and $.5$ lies in this region. Thus every tube has a portion of volume at least $pv$, $p=7/10$, covered by no other tube.

Adjoin to each family the same two vertical tubes, with midpoints at $t=0$ near $x=(1/2,0)$. Choose a positive transverse separation less than $2\delta$ for which their overlap fraction is $\rho=1-\delta^2$. Existence follows by continuity of the intersection volume under translation. The pair is disjoint from the main block and all tubes lie in $\mathbb B$.

\emph{Rectangular bound and union ratio.} If a prism as in \eqref{eq:rect} contains $k$ tubes of the main block, their disjoint portions give $kpv\le 2ab$. The pair contributes at most two, with $a,b\ge2\delta$ if any tube occurs. This proves the rectangular bound.

For disjoint blocks $R$ is the maximum of the two ratios. The main block has $R\le1/p$, and the pair has $R=2/(2-\rho)>1/p$.

\emph{James and averaging constants.} For vectors $x,y$ on a block, not both zero, define the signed average quotient
\[
 Q(x,y)=\frac{\|x+y\|^q+\|x-y\|^q}{2(\|x\|^q+\|y\|^q)}.
\]
Write $c=2^{q-1}$. On the main block the pointwise triangle inequality and convexity give the factor $c$. On each portion covered by only one tube, \eqref{eq:scalar} improves this factor to one. These portions contribute at least $p\sum_i(|x_i|^q+|y_i|^q)$ to $\|x\|^q+\|y\|^q$. Since $\|x\|^q\le N^{q-1}\sum_i|x_i|^q$, we obtain
\[
 Q(x,y)\le c-(c-1)p/N^{q-1}.
\]
On the added pair, \eqref{eq:pairbound} gives
\[
 Q(x,y)\le1+(c-1)\rho,
\]
with equality on the two coordinate vectors. For small $\delta$ this bound dominates the main block bound, since $\delta^2<p/\sqrt N$.

The quotient on the whole space is a weighted mean of the block quotients. The two coordinate vectors of the added pair have equal sum and difference norms. Consequently, for both families,
\[
 J(X_\T)^q=2[1+(c-1)\rho].
\]

On spatially disjoint blocks the constant $B$ is the maximum of the individual constants, by \eqref{eq:duality}. The added pair has $B\le2$ by the two-tube formula in Section~\ref{sec:constants}. The first main block has $B=1$ and the second has $B\asymp\log^2(2N)\asymp L^2$ by the grid calculation in Corollary~\ref{cor:criterion}.
\end{proof}

We now prescribe $B$ as well as the direction list. We compare the volume fraction guaranteed by $\Phi(J(\T_+),1)$ with the actual volume fraction of a second family $\T_-$ with the same data. Taking arbitrarily many copies of a single set gives the endpoint convention $\Phi(2,1)=0$.

\begin{theorem}[Complete tubes with the same cubic averaging constant]\label{th:separation}
Put $c=1/64$, $h=c\,2^{-n}$, $\delta=h/100$ and $N=4^n$. There is an absolute $c_0>0$ such that for all sufficiently large integers $n$ and all $1\le b\le c_0 n^2$ there exist two families $\T_+,\T_-$ of $N$ complete $\delta$-tubes with unit axes in the unit ball. Both have precisely the directions $(u,1)/|(u,1)|$ with $u\in h\{0,\ldots,2^n-1\}^2$, satisfy \eqref{eq:rect} with $H=100$, and have $B(\T_+)=B(\T_-)=b$. They satisfy
\[
 \begin{array}{lll}
 u(\T_+)\asymp 1, & 2-J(\T_+)\asymp b^{-1/2}, &
 \Phi(J(\T_+),1)\asymp b^{-1/2},\\[2pt]
 u(\T_-)\asymp b^{-1}, & 2-J(\T_-)\lesssim b^{-1}. &
 \end{array}
\]
The ratio $\Phi(J(\T_+),1)/u(\T_-)$ has the largest possible order $\sqrt b$ for a common value $B=b$.
\end{theorem}

\begin{proof}
\emph{Upper bound on the separation factor.}
First, $\Phi(j,1)\asymp 2-j$ for $2^{1/q}\le j<2$. Indeed, put $\beta=(j/2)^q$ and apply the bounds in \eqref{series} to $2K_k/k-1$, whose second moment is $1/k$. This gives
\[
 1-\beta-\frac{\beta(\sqrt2-1)}{k}
 \le D_j(k)/k^q\le 1-\beta-\frac{3\beta}{8k}.
\]
The positive zero of the linear interpolant $D_j$ is therefore comparable to $(1-\beta)^{-1}$, which in turn is comparable to $(2-j)^{-1}$. Theorem~\ref{th:exact} gives the claim.

For any two families of at least two tubes with $B=b$, Lemma~\ref{lem:cancellation} and \eqref{eq:vol} give
\[
 \frac{\Phi(J(\T_+),1)}{u(\T_-)}\ \lesssim\ \frac{b^{-1/2}}{b^{-1}}=\sqrt b .
\]

\emph{Common direction grid.}
Write points as $(x,t)\in\R^2\times\R$. On each line $x=a+tu$ take the unit segment with midpoint at $t=0$ and its closed $\delta$-neighbourhood. Every such tube satisfies
\[
 v=\pi\delta^2(1+4\delta/3),\qquad |t|\le0.51,\qquad |x-a-tu|\le2\delta .
\]
On this patch of the sphere the map $(v_1,v_2,v_3)\mapsto (v_1,v_2)/v_3$ is $2$-Lipschitz. Hence the directions are separated by at least $h/2=50\delta$.

For a prism $a_1\times a_2\times 2$ containing tubes, $a_2\ge a_1\ge2\delta$ after relabelling. Their directions lie in two orthogonal bands of half-widths $a_i$. Disjoint spherical caps of chordal radius $\delta$ lie in the intersection of the enlarged bands of half-widths $a_i+\delta$. If $a_2\le1/4$, projection onto the two band coordinates bounds this area by $16(a_1+\delta)(a_2+\delta)$. Otherwise we use the first band's area $4\pi(a_1+\delta)$. Dividing by the cap area $\pi\delta^2$ proves the bound $100a_1a_2\delta^{-2}$.

\emph{The family $\T_+$.}
Take $x=(t+\tau)u$ with $0\le\tau\le1$. For $0.1\le t\le0.4$ the sections are disjoint and contain disks of radius $\delta$. Thus Lemma~\ref{lem:cancellation} gives
\[
 u(\T_+)\gtrsim1,\qquad
 2-J(\T_+)\asymp B^{-1/2}.
\]

At $\tau=1$ the tubes are disjoint, so $B=1$. At $\tau=0$, let $m_t$ be the slice multiplicity. For $\delta\le t\le1/4$, its integral is at least $\pi N\delta^2$ and its support lies in a disk of radius $O(t)$. Since $N\delta^2$ is constant, H\"older's inequality implies
\[
 \int m_t^{3/2}\gtrsim
 \frac{(N\delta^2)^{3/2}}{t}\gtrsim \frac{1}{t}.
\]
Integrating and taking all coefficients one gives $A\gtrsim n$, and hence $B\gtrsim n^2$.

Translations of the indicators are continuous in $L^q$. Compactness of the coefficient sphere then implies continuity of $A$ and $B$ as functions of $\tau$. Every required value $b$ is attained.

\emph{The family $\T_-$.}
Use a binary construction in both coordinates. For related constructions of Kakeya sets of small volume see Keich \cite{K} and Fern\'andez-Delgado and de la Salle \cite{FdS}. We need control of the cubic constant along with the volume, and we keep the direction grid fixed.

For each integer $l$ from $0$ to $n$ write $W_l=2^l h$. Express one coordinate of a slope uniquely as
\[
 u_i=w+W_l\sum_{r=1}^l e_r2^{-r},\qquad
 w=W_l\lfloor u_i/W_l\rfloor,\qquad e_r\in\{0,1\}.
\]
For this coordinate set
\begin{equation}\label{eq:digit}
 X_l(u_i,t)=(4+t)w+W_l\sum_{r=1}^l e_r2^{-r}(t-s_{r,l}),
 \qquad s_{r,l}=-3/4+3r/(2l),
\end{equation}
where $X_0(u_i,t)=(4+t)u_i$ when the sum is empty. Use both coordinates independently to define the family $\T_l$. All slopes have the required values. The absolute value of either transverse coordinate is bounded by $6c$ on $|t|\le0.51$. All tubes in these constructions, including the interpolations below, lie in the unit ball.

We first show that
\[
 B_l=B(\T_l)\lesssim (1+l)^2,\qquad B_0=1.
\]
Distinct coarse offsets $w$ in a coordinate differ in their first terms by at least $3.49W_l$, while each tail has size at most $1.26W_l$. Thus within distance $4\delta$ of a given coordinate line at any common height only its own block of $2^l$ slopes contributes. For a fixed tube let $p_i(t)$ count the slopes in coordinate $i$ with line value within $4\delta$ of its value at $t$. A line differing by $rh$ in slope contributes for length at most $8\delta/(|r|h)$ if $r\ne0$. Therefore
\[
 \int_{-0.51}^{0.51}p_i(t)\dd t\le 1.02+
 \frac{16\delta}{h}\sum_{r=1}^{2^l-1}\frac1r\lesssim 1+l .
\]
On a tube, $m\le p_1(t)p_2(t)$. Each section has area $O(v)$, so Cauchy--Schwarz in $t$ gives
\[
 \int_T\sqrt m\lesssim v\int_{-0.51}^{0.51}\sqrt{p_1(t)p_2(t)}\dd t
 \lesssim v(1+l).
\]
The pointwise estimate $G_a^q\le\sqrt m\sum_i |a_i|^q\one_{T_i}$ yields $A\lesssim1+l$ upon integration. At $l=0$ the tubes are disjoint, giving $B_0=1$.

\emph{Small union along the interpolation.}
Join $\T_{l-1}$ to $\T_l$ by linear interpolation of the intercepts, with parameter $\xi\in[0,1]$. We show that throughout this path
\begin{equation}\label{eq:digitpath}
 u(\T)\lesssim l^{-2}.
\end{equation}
For $l<20$ this follows from $u(\T)\le1$ after enlarging the constant. Take $l\ge20$.

Fixing the first $n-l+1$ binary digits of a coordinate leaves $\nu=l-1$ digits. Apart from a common translation the coordinate values in this group are
\[
 W_\nu\sum_{r=1}^{\nu}e_r2^{-r}(t-s'_r),\qquad
 s'_r=(1-\xi)s_{r,\nu}+\xi s_{r+1,l}
     =3/4-(\nu-r)d',\quad
 d'=\tfrac32\left(\frac{1-\xi}{\nu}+\frac{\xi}{l}\right).
\]
For each $|t|\le0.51$ take the first $k$ with $s'_k\ge t$. We have $s'_1<-0.51$, $s'_\nu=0.75$ and $\nu-k\ge0.16\nu-1$. Fixing the first $k-1$ of the remaining digits leaves a range of length at most
\[
 W_\nu d'\sum_{r=k}^{\nu}(r-k+1)2^{-r}\lesssim W_\nu\,2^{-k}/l .
\]
Including the tube widths and summing these ranges gives a total length in the group of at most $C(W_\nu/l+2^k\delta)$. Since
\[
 \frac{2^k\delta}{W_\nu}=\frac{2^{k-\nu}}{100}
 \lesssim2^{-0.16\nu}\lesssim\frac1l,
\]
the length is $O(W_\nu/l)$.

Summing over $2^{n-\nu}$ groups gives length $O(c/l)$ in each coordinate. The union slice lies in the product of the two coordinate sets. Integration in $t$ and division by $Nv\asymp c^2$ prove \eqref{eq:digitpath}.

\emph{Matching the two constants.}
The endpoint satisfies $B_n\ge1/u(\T_n)\gtrsim n^2$. Reduce $c_0$ if necessary. For $b>1$ let $l$ be the first index with $B_l\ge b$. Since $B_{l-1}<b\le B_l$, continuity along the interpolation gives a family with $B=b$.

Now $b\le B_l\lesssim l^2$, so \eqref{eq:digitpath} gives $u(\T_-)\lesssim1/b$. The union test and Lemma~\ref{lem:cancellation} finish the proof. For $b=1$ take disjoint tubes.
\end{proof}

Taking $b=c_0n^2$ gives a factor comparable to $\log(1/\delta)$. Any lower bound for the volume fraction that depends only on the grid, $\delta$ and $B$ must apply to $\T_-$, so it cannot exceed $C/b$ at those data. For $\T_+$, the James constant alone guarantees at least $c'/\sqrt b$ by Theorem~\ref{th:exact}. The construction itself gives the stronger bound $u(\T_+)\gtrsim1$ through the portions covered exactly once.

The comparison measures the information retained by the two constants. The direct construction of Theorem~\ref{th:poly} uses the additional hypothesis \eqref{eq:polyaxis}. An independent proof of $\chi_{j_*}(\T,1)\lesssim_\eps\delta^{-\eps}$ for every family in Corollary~\ref{cor:criterion} would require a further geometric argument.

\section*{AI statement}
OpenAI's ChatGPT contributed to the development of the mathematical proofs in this paper.

\end{document}